\documentclass[11pt,a4paper]{article}
\usepackage[margin=2.45cm,headheight=14pt]{geometry}
\usepackage[T1]{fontenc}
\usepackage[utf8]{inputenc}
\usepackage{lmodern,amsmath,amssymb,amsthm,mathtools,booktabs,array}
\usepackage{placeins}
\usepackage{microtype,enumitem,fancyhdr,xcolor,float,graphicx,hyperref}
\definecolor{inklink}{HTML}{195575}
\hypersetup{colorlinks=true,linkcolor=inklink,citecolor=inklink,urlcolor=inklink,bookmarksdepth=2,
 pdftitle={Minimax Robust Mean Estimation under Anisotropic Gaussian Noise and Star-Shaped Constraints},
 pdfauthor={Aymen Hammami},pdfsubject={Sharp rates on Euclidean balls and known subspaces}}
\setlist{topsep=4pt,itemsep=2pt,parsep=0pt}
\newtheorem{theorem}{Theorem}[section]
\newtheorem{proposition}[theorem]{Proposition}
\newtheorem{lemma}[theorem]{Lemma}
\newtheorem{corollary}[theorem]{Corollary}
\theoremstyle{definition}\newtheorem{definition}[theorem]{Definition}
\theoremstyle{remark}\newtheorem{remark}[theorem]{Remark}
\newcommand{\R}{\mathbb R}
\newcommand{\E}{\mathbb E}
\newcommand{\PP}{\mathbb P}
\newcommand{\NN}{\mathcal N}
\newcommand{\KL}{\operatorname{KL}}
\newcommand{\TV}{\operatorname{TV}}
\newcommand{\tr}{\operatorname{tr}}
\newcommand{\diam}{\operatorname{diam}}
\newcommand{\Risk}{\mathcal R_{N,k}}
\newcommand{\eps}{\varepsilon}
\newcommand{\norm}[1]{\left\lVert #1\right\rVert}
\newcommand{\ind}{\mathbf 1}
\newcommand{\ps}{\psi_{N,k}}
\newcommand{\bs}{b_{N,k}}
\newcommand{\dm}{d_{\Sigma}}
\newcommand{\om}{\omega_{K,\Sigma}}
\DeclareMathOperator*{\argmin}{arg\,min}
\DeclareMathOperator{\spanop}{span}
\title{\vspace{-1.1cm}Minimax Robust Mean Estimation under Anisotropic Gaussian Noise and Star-Shaped Constraints\\[6pt]
\large Sharp rates on Euclidean balls and known subspaces}
\author{Aymen Hammami\\[4pt]
  \small Université Paris 1 Panthéon-Sorbonne, SAMM (UR 4543), Paris, France\\[2pt]
  \small Corresponding author \enspace\href{mailto:Aymen.Hammami@univ-paris1.fr}{\nolinkurl{Aymen.Hammami@univ-paris1.fr}}}
\date{}
\begin{document}
\maketitle
\begin{abstract}
We study the estimation of a Gaussian mean constrained to a Euclidean ball of radius $R$ in a known affine subspace. The covariance $\Sigma\succ0$ is known. An adversary may inspect all $N$ observations and replace up to $k$ of them. For every integer $k$ with $0\le 2k<N$, we determine the minimax expected squared Euclidean error up to universal constants. Let the columns of $B$ form an orthonormal basis for the direction space. With $V=(B^\top\Sigma^{-1}B)^{-1}$ and $\varepsilon=k/N$, the rate is
\[
\min\!\left\{R^2,\frac{\operatorname{tr}(V)}{N-2k}
  +\lambda_{\max}(V)\varepsilon^2\log\frac{e}{1-2\varepsilon}\right\}.
\]
An exact reduction to the subspace preserves the replacement budget. We obtain the upper bound by taking directional medians within spectral blocks. The lower bound combines posterior symmetrization with a one-dimensional bound along a diameter. We also give sufficient conditions under which blocks of bounded dimension attain the same rate. In Gaussian simulations, we compare four estimators on the same contaminated samples. For more general star-shaped sets, we give risk bounds that account for the different geometries of testing and loss.

\end{abstract}

\section{Introduction}
\paragraph{Main result (Theorem~\ref{thm:ball}).}
Suppose a sensor measures a position in a known affine subspace, at distance at most $R$ from a reference point in that subspace. The $N$ readings are independent Gaussian vectors with a common mean and known covariance $\Sigma$. After observing them, an adversary may replace up to $k<N/2$ readings. Let the columns of $B$ form an orthonormal basis for the direction space and write $V=(B^\top\Sigma^{-1}B)^{-1}$. Up to universal constants, the minimax expected squared error is the following sum capped at $R^2$:
\[
 \underbrace{\frac{\tr(V)}{N-2k}}_{\text{sampling}}
 \;+\;
 \underbrace{\lambda_{\max}(V)(k/N)^2\log\!\frac{eN}{N-2k}}_{\text{contamination}} .
\]
The sampling term depends on the variances in all directions. The contamination term depends only on the largest of those variances. Taking $R=\infty$ gives the rate on the whole subspace. Section~\ref{sec:ball} gives the proof. Peng and Neykov~\cite[Section~2.1]{PengNeykov2026} obtained the isotropic case.

We measure squared Euclidean error in the original coordinates. If $X\sim\NN(\theta,\Sigma)$, whitening yields $\Sigma^{-1/2}X\sim\NN(\Sigma^{-1/2}\theta,I)$. In the new coordinates the loss becomes
\[
 \norm{\widehat\theta-\theta}_2^2
 =\norm{\Sigma^{1/2}(\widehat z-z)}_2^2 .
\]
A bound using only $\lambda_{\max}(\Sigma)$ assigns the largest variance to every direction. When the mean lies in a known subspace, observations in its orthogonal complement can also carry information about the mean through their correlations with observations in the subspace. Spectral blocks account for the different variances, and a projection based on the precision matrix uses the correlations.

\subsection{Relation to earlier work}
Huber's contamination model \cite{Huber1964} and the decision theory of Chen, Gao, and Ren \cite{ChenGaoRen2016} describe how contamination can make different parameter values difficult to distinguish. Here the adversary can inspect the clean sample before choosing which observations to replace, subject to a fixed budget. Prasadan and Neykov \cite{PrasadanNeykov2026} study star-shaped constraints under isotropic Gaussian noise. Peng and Neykov \cite{PengNeykov2026} obtain the isotropic rate for the full range $k<N/2$. In Section~3 they ask how the result changes for a general known covariance, since whitening also changes the loss. For an unrestricted mean, Minasyan and Zhivotovskiy \cite{MinasyanZhivotovskiy2025} obtain sharp anisotropic deviation bounds for sufficiently small contamination.

Comparison of clean linear Gaussian experiments is classical \cite{HansenTorgersen1974}. Ren et al.\ \cite[Lemma~1]{Ren2020} show in a sensor model that each Gaussian measurement block can be compressed to a sufficient statistic even with a fixed set of compromised sensors. In our setting the adversary can also use the data to choose which observations to replace. Section~\ref{sec:reduction} shows that the full and reduced experiments have the same minimax risk under this rule. The main statistical consequence is the full-range anisotropic rate on balls in that subspace. The isotropic special case and the posterior symmetrization used in its proof are due to Peng and Neykov \cite{PengNeykov2026}.

Diakonikolas et al.\ \cite[Section~3]{Diakonikolas2018} combine projected medians over a net of directions to estimate a Gaussian mean. Dalalyan and Minasyan \cite{DalalyanMinasyan2022} analyse a polynomial-time estimator with a guarantee in terms of effective rank. Bateni, Minasyan, and Dalalyan \cite{Bateni2025} study iterative spectral dimension reduction under sub-Gaussian noise. Corollary~\ref{cor:small-blocks} quantifies, in expected squared loss for every $2k<N$, the effect of capping the block dimension in Theorem~\ref{thm:ball}.

Table~\ref{tab:prior-rates} compares the Gaussian results most closely related to Theorem~\ref{thm:ball}. For an unrestricted mean, Theorem~1 of Minasyan and Zhivotovskiy uses a tuning parameter of the order of the effective rank of $\Sigma$. Their Section~5 explains how to choose it from the data under a sample-size condition \cite{MinasyanZhivotovskiy2025}. Our estimator uses the known covariance. Theorem~\ref{thm:ball} incorporates a radius constraint within the subspace and covers budgets as large as $k=(N-1)/2$ for odd $N$.

\begin{table}[htbp]
\centering\footnotesize
\setlength{\tabcolsep}{3pt}\renewcommand{\arraystretch}{1.14}
\caption{Gaussian mean estimation under strong contamination. The guarantees distinguish expected squared loss from deviation bounds.}\label{tab:prior-rates}
\begin{tabular}{@{}>{\raggedright\arraybackslash}p{.150\linewidth}>{\raggedright\arraybackslash}p{.243\linewidth}>{\raggedright\arraybackslash}p{.14\linewidth}>{\raggedright\arraybackslash}p{.20\linewidth}>{\raggedright\arraybackslash}p{.197\linewidth}@{}}
\toprule
Study & Covariance and mean & Fraction replaced & Guarantee & Computation\\
\midrule
Prasadan and Neykov \cite{PrasadanNeykov2026} &
Isotropic. Star-shaped set. Unknown scale for bounded sets. &
$\eps\le 1/2-\kappa$, fixed $\kappa>0$ &
Minimax squared risk via local entropy &
Tournaments on a tree of local packings\\[3pt]
Peng and Neykov \cite{PengNeykov2026} &
Known $\sigma^2 I$. Star-shaped set, including a ball. &
All $2k<N$ &
Minimax squared risk uniform in $\eps$ &
Tournaments on a tree of local packings\\[3pt]
Minasyan and Zhivotovskiy \cite{MinasyanZhivotovskiy2025} &
General, possibly unknown $\Sigma$. Unrestricted mean. &
$\eps<c_0$, absolute constant &
Optimal high-probability Euclidean deviation &
Smoothed directional medians. Polynomial-time guarantee not established\\[3pt]
Bateni et al.\ \cite{Bateni2025} &
General $\Sigma$, known in Theorem~1. Unrestricted mean. &
$\eps\le\eps_*<1/2$ &
High-probability deviation with logarithmic factors and $(1-2\eps_*)^{-1}$ &
Polynomial-time iterative spectral dimension reduction\\[3pt]
Theorem~\ref{thm:ball} &
Known general $\Sigma$. Ball of finite or infinite radius in a known affine subspace. &
All $2k<N$ &
Minimax squared risk uniform in $\eps$ &
Blockwise medians. Cost and conditions in Corollary~\ref{cor:small-blocks}\\
\bottomrule
\end{tabular}
\end{table}

\subsection{Organization}
Section~\ref{sec:model} specifies the experiment. Section~\ref{sec:reduction} derives its lower-dimensional covariance. Sections~\ref{sec:geometry}--\ref{sec:upper} give bounds for general parameter sets. Sections~\ref{sec:line} and~\ref{sec:ball} give matching rates on segments, balls, and full subspaces. Section~\ref{sec:examples} treats unions of segments. Section~\ref{sec:numerical} compares estimators in the known-covariance Gaussian model. Appendix~\ref{sec:classification} presents an exploratory study of handwritten digit classification.

\section{Model, loss, and notation}\label{sec:model}
Let $\Sigma$ be a known positive-definite $d\times d$ matrix. Let $K\subseteq\R^d$ be nonempty and Borel measurable. The clean sample is
\begin{equation}\label{eq:model}
 X_1^0,\ldots,X_N^0\stackrel{\mathrm{iid}}{\sim}P_\theta:=\NN(\theta,\Sigma),\qquad \theta\in K.
\end{equation}
For vectors of observations $x,y\in(\R^d)^N$, write
\[
 d_H(x,y)=\sum_{i=1}^N\ind\{x_i\ne y_i\}.
\]
An admissible adversary is a measurable, possibly randomized transformation $A$ such that $d_H(A(x),x)\le k$ almost surely for every clean input $x$. The transformation may depend jointly on all observations. We assume
\begin{equation}\label{eq:budget}
 N\ge1,\quad k\in\{0,\ldots,N-1\},\quad 2k<N,\quad \eps=k/N.
\end{equation}
The observed sample is $X=A(X^0)$. The minimax squared Euclidean risk is
\begin{equation}\label{eq:risk}
 \Risk(K,\Sigma)
 =\inf_{\widehat\theta}\sup_{\theta\in K}\sup_{A:d_H(A(x),x)\le k}
 \E_{\theta,A}\norm{\widehat\theta(X)-\theta}_2^2.
\end{equation}
Estimators may be randomized and need not take values in $K$. The covariance, $K$, $N$, and $k$ may be known to the estimator. Expectations include all randomization. The lower bounds use the fact that the adversary may choose a different attack for each parameter value.

\begin{definition}
A set $K$ is star-shaped with centre $c\in K$ if $c+t(x-c)\in K$ for every $x\in K$ and $t\in[0,1]$. Its Euclidean diameter is $D=\diam(K)$, possibly infinite.
\end{definition}
The Mahalanobis distance and the associated loss modulus are
\begin{align}
 \dm(\theta,\eta)&=\sqrt{(\theta-\eta)^\top\Sigma^{-1}(\theta-\eta)},\label{eq:metric}\\
 \om(r)&=\sup\{\norm{\theta-\eta}_2:\theta,\eta\in K,\ \dm(\theta,\eta)\le r\},\qquad r\ge0.\label{eq:modulus}
\end{align}
In particular, $\om(0)=0$, and $\om(r)\le\sqrt{\lambda_{\max}(\Sigma)}r$ for finite $r$, including when $K$ is unbounded.

We use the scalar contamination and sampling scales
\begin{equation}\label{eq:psi}
 \bs=\eps^2\log\frac{e}{1-2\eps},\qquad
 \ps=\frac1N+\bs.
\end{equation}
All logarithms are natural. Constants denoted $C$ or $c$ are universal unless specified otherwise. They do not depend on $d,N,k,K$, or $\Sigma$. The notation $a\asymp b$ means $c b\le a\le C b$ for universal constants $0<c\le C<\infty$. The standard normal density and distribution function are $\phi$ and $\Phi$.

\section{An exact subspace reduction}\label{sec:reduction}
Let $B\in\R^{d\times r}$ have orthonormal columns. Write
\begin{equation}\label{eq:V}
 V=(B^\top\Sigma^{-1}B)^{-1},\qquad
 L=VB^\top\Sigma^{-1},\qquad S=\Sigma-BVB^\top.
\end{equation}
The matrix $V$ is positive definite. The residual covariance $S$ is positive semidefinite and may be singular. In general, $V$ differs from the covariance $B^\top\Sigma B$ of the orthogonal projection.

\begin{theorem}[Corruption-preserving reduction]\label{thm:reduction}
For every nonempty Borel set $C\subseteq\R^r$ and every budget satisfying \eqref{eq:budget},
\begin{equation}\label{eq:reduction}
 \Risk(BC,\Sigma)=\Risk(C,V).
\end{equation}
The risk on the right is defined using $r$-dimensional Gaussian observations, the same $N,k$, and squared Euclidean loss. The statement also holds after a known translation of the parameter set.
\end{theorem}
\begin{proof}
Suppose first that the clean mean is $B\beta$. For one observation define $T=LX^0$ and $E=X^0-BT$. Since $LB=I_r$,
\[
 T\sim\NN(\beta,V),\qquad E\sim\NN(0,S),\qquad X^0=BT+E.
\]
Moreover,
\[
 \operatorname{Cov}(T,E)=L\Sigma-VB^\top=0.
\]
Joint Gaussianity implies independence, even when $S$ is singular. These identities hold independently across observations.

For the upper inequality, take any estimator $\widehat\beta$ in the reduced experiment and apply $B\widehat\beta$ to $LX_1,\ldots,LX_N$. An original attack changes at most $k$ projected observations. More formally, any attack on the original experiment can be simulated in the reduced experiment by generating independent residuals $E_i\sim\NN(0,S)$, forming $BT_i+E_i$, applying the original attack, and projecting with $L$. This is an admissible randomized reduced attack. Since $B$ is an isometry, the squared loss is unchanged. Taking suprema and then infima gives $\Risk(BC,\Sigma)\le\Risk(C,V)$.

For the reverse inequality, fix any estimator $\widehat\theta$ in the original experiment. From a reduced observed sample $y_1,\ldots,y_N$, generate independent residuals $E_i\sim\NN(0,S)$ and output
\[
 \widetilde\beta(y)=B^\top\widehat\theta(By_1+E_1,\ldots,By_N+E_N).
\]
Take any reduced attack $A_r$ applied to the clean $T$ sample. In the original experiment, compute $T_i=LX_i^0$ and $E_i=X_i^0-BT_i$, and replace the sample by
\[
 X_i'=B\{A_r(T)\}_i+E_i.
\]
This changes no more than $k$ observations. The residuals remain independent of the attacked reduced sample, since $A_r$ uses only $T$ and its own independent randomization. Thus the law of $X'$ is exactly the regeneration law defining $\widetilde\beta$. Finally,
\[
 \norm{B^\top\widehat\theta-\beta}_2^2
 \le\norm{\widehat\theta-B\beta}_2^2.
\]
The worst-case risk of the original estimator is at least the worst-case risk of the constructed reduced estimator, and hence at least $\Risk(C,V)$. Taking the infimum over original estimators proves equality. A known translation is removed before applying the argument.
\end{proof}

\begin{remark}
A clean-data sufficiency argument alone would not establish \eqref{eq:reduction}. The proof must check that both transformations preserve a deterministic replacement budget and that the regenerated residual law is parameter independent. This is why reduction is performed observation by observation rather than by retaining only the sample mean.
\end{remark}

\begin{corollary}[Classical uncontaminated benchmark]\label{cor:clean}
For $C=\R^r$ and $k=0$,
\begin{equation}\label{eq:clean}
 \mathcal R_{N,0}(B\R^r,\Sigma)=\frac{\tr(V)}{N}.
\end{equation}
For a nonzero vector $v$ and the unrestricted line $K=\{tv:t\in\R\}$, this equals $\norm{v}_2^2/(N v^\top\Sigma^{-1}v)$.
\end{corollary}
\begin{proof}
In the reduced experiment the sample mean has constant risk $\tr(V)/N$. For a lower bound, consider the prior $\beta\sim\NN(0,a^2 I_r)$. Its posterior covariance is $(a^{-2}I_r+NV^{-1})^{-1}$, so the maximal risk of any estimator is at least the trace of this matrix. Let $a\to\infty$ and use Theorem~\ref{thm:reduction}. The line formula follows by taking $B=v/\norm{v}_2$.
\end{proof}
The identity is a classical Gaussian benchmark, not an original contribution. For a bounded segment the unrestricted-line identity need not remain true: the constraint can reduce the risk.

\section{Information geometry and loss geometry}\label{sec:geometry}
\begin{lemma}[Gaussian distances]\label{lem:gaussian}
Let $g(r)=2\Phi(r/2)-1$. For the family in \eqref{eq:model},
\begin{align}
 \TV(P_\theta,P_\eta)&=g(\dm(\theta,\eta)),\label{eq:tv}\\
 \KL(P_\theta,P_\eta)&=\tfrac12\dm(\theta,\eta)^2.\label{eq:kl}
\end{align}
The total variation distance between the clean product distributions is $g(\sqrt N\dm(\theta,\eta))$. The function $g$ is increasing and concave on $[0,\infty)$, and
\begin{equation}\label{eq:g}
 g(r)\le\frac{r}{\sqrt{2\pi}},\qquad
 g^{-1}(u)=2\Phi^{-1}((1+u)/2),\quad 0\le u<1.
\end{equation}
\end{lemma}
\begin{proof}
Writing $h=\theta-\eta$, the set where the density of $P_\theta$ exceeds that of $P_\eta$ is
\[
 A_{\theta,\eta}=\{x:h^\top\Sigma^{-1}(x-(\theta+\eta)/2)>0\}.
\]
If $r=\dm(\theta,\eta)>0$, the expression divided by $r$ has means $r/2$ and $-r/2$, respectively, and variance one. Integrating the density difference on this halfspace gives \eqref{eq:tv}. Expected log likelihood ratios give \eqref{eq:kl}. Apply the same calculation in dimension $Nd$ to obtain the product formula. Finally, $g'(r)=\phi(r/2)$, so $g'(r)\le\phi(0)$ and $g''(r)\le0$ for $r\ge0$. The case $r=0$ follows by continuity.
\end{proof}

\begin{lemma}[Star-shaped scaling]\label{lem:scaling}
If $K$ is star-shaped, then for $0<a\le1$ and $r\ge0$,
\begin{equation}\label{eq:scaling}
 \om(ar)\ge a\om(r).
\end{equation}
Equivalently, $\om(cr)\le c\om(r)$ for $c\ge1$.
\end{lemma}
\begin{proof}
For any admissible pair $\theta,\eta$ in \eqref{eq:modulus}, contract both points towards the same star centre by the factor $a$. Their Euclidean and Mahalanobis distances are both multiplied by $a$. Take the supremum, using approximating pairs if a supremum is not attained.
\end{proof}
Define the directional variance along secants of $K$ by
\begin{equation}\label{eq:Lambda}
 \Lambda(K,\Sigma)=\sup_{h\in K-K,\ h\ne0}
 \frac{\norm{h}_2^2}{h^\top\Sigma^{-1}h},
\end{equation}
with value zero for a singleton. Then
\begin{equation}\label{eq:omega-bound}
 \om(r)\le\min\{D,\sqrt{\Lambda(K,\Sigma)}\,r\},\qquad
 \Lambda(K,\Sigma)\le\lambda_{\max}(\Sigma).
\end{equation}
The modulus retains local diameter information that the scalar $\Lambda$ discards. It also retains the orientation of the constraint, unlike a bound using only $\lambda_{\max}(\Sigma)$.

\section{Finite-sample lower bounds}\label{sec:lower}
\subsection{A binomial coupling bound}
The argument applies to any two distributions on Euclidean space. We state the bound in terms of the distance between their parameters, which determines the estimation loss.

\begin{theorem}[Exact-budget coupling lower bound]\label{thm:coupling}
Let $P_0,P_1$ be two clean single-observation laws with parameters $\theta_0,\theta_1\in\R^d$. Put $p=\TV(P_0,P_1)$. Under at most $k$ replacements,
\begin{equation}\label{eq:binomial-lower}
 \inf_{\widehat\theta}\max_{b\in\{0,1\}}\sup_A
 \E_{b,A}\norm{\widehat\theta-\theta_b}_2^2
 \ge\frac{\norm{\theta_0-\theta_1}_2^2}{8}
 \PP\{\operatorname{Bin}(N,p)\le2k\}.
\end{equation}
\end{theorem}
\begin{proof}
Take independent maximal couplings $(U_i,V_i)$ of $P_0$ and $P_1$. One construction first samples the common part of their densities with probability $1-p$ and otherwise samples from the two residual parts. The residual parts are mutually singular. Therefore $\PP(U_i\ne V_i)=p$, and
\[
 M=\#\{i:U_i\ne V_i\}\sim\operatorname{Bin}(N,p).
\]
On the event $M\le2k$, build a common sample $Z$: among the mismatch indices, in their natural order, take $Z_i=V_i$ at the first $\min(k,M)$ indices and $Z_i=U_i$ at all remaining indices. At matches use their common value. The Hamming distances of $Z$ from both $U$ and $V$ are at most $k$.

Given only $U$, the first adversary draws $V$ from the conditional coupling law and outputs $Z$ when $M\le2k$, otherwise $U$. Given only $V$, the second adversary uses the reverse conditional law and outputs the same $Z$ on success, otherwise $V$. Such conditional laws exist on Euclidean spaces. Both attacks are admissible. Coupling their outputs as above shows that the attacked laws $Q_0,Q_1$ satisfy
\[
 \TV(Q_0,Q_1)\le\PP(M>2k).
\]
For any estimator, classify the parameter by choosing whichever of $\theta_0,\theta_1$ is closer to the estimate. A classification error entails squared estimation loss at least $\norm{\theta_0-\theta_1}_2^2/4$. The sum of the two testing error probabilities is at least $1-\TV(Q_0,Q_1)$. Averaging the two risks proves \eqref{eq:binomial-lower}.
\end{proof}
Hamming-distance couplings for robust testing and estimation appear in Acharya, Sun, and Zhang \cite{Acharya2021}. Peng and Neykov \cite[Appendix~C]{PengNeykov2026} use a common mixture in a related binomial construction. Coupling the two clean laws directly gives the threshold $2k$ in \eqref{eq:binomial-lower}, since the adversary on each side can change $k$ observations.

\subsection{A modulus bound throughout the contamination range}
\begin{theorem}[Two-metric geometric lower bound]\label{thm:modulus}
For every nonempty Borel star-shaped $K$ and every known positive-definite $\Sigma$,
\begin{equation}\label{eq:main-lower}
 \Risk(K,\Sigma)\ge\frac1{96}\,
 \om\!\left(\sqrt{\ps}\right)^2.
\end{equation}
No boundedness assumption on $K$ is needed.
\end{theorem}
\begin{proof}
First use the identity attack. For any pair with $\dm(\theta_0,\theta_1)\le N^{-1/2}$, Lemma~\ref{lem:gaussian} and the two-point testing argument give
\[
 \Risk(K,\Sigma)\ge\frac{1-g(1)}8\norm{\theta_0-\theta_1}_2^2.
\]
Since $g(1)\le1/\sqrt{2\pi}<1/2$, taking suprema yields
\begin{equation}\label{eq:clean-modulus}
 \Risk(K,\Sigma)\ge\frac1{16}\om(N^{-1/2})^2.
\end{equation}
For $k=0$ this already proves the result. Assume $k\ge1$.

If $\eps\le3/8$, put $p=\eps$ and $r=g^{-1}(p)$. For every pair at Mahalanobis distance at most $r$, the mismatch count in Theorem~\ref{thm:coupling} is stochastically dominated by $\operatorname{Bin}(N,p)$, of mean $k$. Markov's inequality gives
\[
 \PP\{\operatorname{Bin}(N,p)>2k\}\le\frac{k}{2k+1}<\frac12.
\]
Also, by \eqref{eq:g},
\[
 r\ge\sqrt{2\pi}\eps
 \ge\eps\sqrt{\log(4e)}\ge\sqrt{\bs}.
\]
Thus $\Risk(K,\Sigma)\ge\om(\sqrt{\bs})^2/16$ in this regime.

If $\eps>3/8$, put $m=N-2k\ge1$, $u=m/N<1/4$, and $p=1-2u$. Then
\[
 r=g^{-1}(p)=2\Phi^{-1}(1-u).
\]
For $S_0\sim\operatorname{Bin}(N,2u)$ we have $\E S_0=2m$ and $\E S_0^2\le4m^2+2m$. The elementary second-moment bound gives
\begin{equation}\label{eq:pz}
 \PP(S_0\ge m)\ge\frac{m^2}{4m^2+2m}\ge\frac16.
\end{equation}
For completeness, this follows from Cauchy--Schwarz applied to $S_0\ind\{S_0\ge\frac12\E S_0\}$, the usual Paley--Zygmund argument. Because $N-S_0\sim\operatorname{Bin}(N,p)$, \eqref{eq:pz} is the required overlap probability. Lemma~\ref{lem:quantile} below gives
\[
 r^2\ge\frac4{13}\log(e/u)
 \ge\eps^2\log(e/u)=\bs,
\]
since $\eps^2<1/4<4/13$. Theorem~\ref{thm:coupling} now yields
\begin{equation}\label{eq:contam-modulus}
 \Risk(K,\Sigma)\ge\frac1{48}\om(\sqrt{\bs})^2.
\end{equation}
Set $r_*=\max\{N^{-1/2},\sqrt{\bs}\}$. The two bounds give $\Risk(K,\Sigma)\ge\om(r_*)^2/48$. Since $\sqrt{\ps}\le\sqrt2\,r_*$, Lemma~\ref{lem:scaling} gives \eqref{eq:main-lower}.
\end{proof}

\begin{remark}[What the bound does not measure]
The modulus detects a difficult pair of parameters. It does not encode the number of difficult directions. For example, on $K=\R^d$ with $\Sigma=I_d$ it gives only a scale of $\ps$, whereas the clean risk is $d/N$. A packing or other complexity argument is needed for the sampling contribution in higher dimensions. Thus \eqref{eq:main-lower} is not a general minimax characterization.
\end{remark}

\subsection{A mixed-metric packing bound}
\begin{proposition}[Euclidean separation inside a Mahalanobis ball]\label{prop:fano}
Suppose $\theta_1,\ldots,\theta_M\in K$, $M\ge2$, satisfy
\[
 \norm{\theta_i-\theta_j}_2\ge2s\quad(i\ne j),\qquad
 \dm(\theta_i,\theta_*)\le r\quad(1\le i\le M)
\]
for a reference point $\theta_*\in\R^d$. Then
\begin{equation}\label{eq:fano}
 \Risk(K,\Sigma)\ge s^2
 \left[1-\frac{Nr^2/2+\log2}{\log M}\right]_+.
\end{equation}
\end{proposition}
\begin{proof}
Use the identity attack and put the uniform prior on the $M$ points. Let $J$ be the index and $Z$ the clean sample. Map the output of any estimator to a nearest packing point. On a decoding error its distance to the true point is at least $s$.

Let $p_e$ be the decoding error probability. The conditional entropy satisfies $H(J\mid Z)\le\log2+p_e\log M$: introduce the error indicator, whose entropy is at most $\log2$, and then condition on whether an error occurred. Since $H(J)=\log M$, this implies $p_e\ge1-(I(J;Z)+\log2)/\log M$.

For any reference law $Q$, the mean divergence to $Q$ is the mutual information plus the divergence of the marginal law of $Z$ to $Q$. Hence
\[
 I(J;Z)\le\frac1M\sum_{i=1}^M\KL(P_{\theta_i}^{\otimes N},P_{\theta_*}^{\otimes N})\le Nr^2/2.
\]
Multiplying the error bound by $s^2$ proves the claim. This is the standard Fano argument, written here to make the two metrics explicit.
\end{proof}
The identity attack accounts for the factor $N$ in \eqref{eq:fano}. For a ball, the posterior symmetrization in Section~\ref{sec:ball} yields the stronger obstruction at effective sample size $N-2k$.

\section{A finite-net upper bound}\label{sec:upper}
Assume in this section that $K$ is compact. Let $F=\{\theta_1,\ldots,\theta_M\}\subseteq K$ be an $\eta$-net in Mahalanobis distance. Such a finite net exists because $\Sigma$ is positive definite. Let $p_a$ denote the density of $P_{\theta_a}$ and define the finite comparison class
\[
 \mathcal A_F=\{A_{ab}:1\le a,b\le M\},\qquad A_{ab}=\{x:p_a(x)>p_b(x)\},
\]
where $A_{aa}=\varnothing$. More explicitly, for distinct candidates $A_{ab}=\{x:p_a(x)>p_b(x)\}$. Let $P_N^X$ be the empirical distribution of the observed sample and define
\begin{equation}\label{eq:md}
 D_a(X)=\max_{A\in\mathcal A_F}|P_N^X(A)-P_{\theta_a}(A)|,\qquad
 \widehat\theta_F=\theta_{\widehat a},\quad
 \widehat a=\min\argmin_{1\le a\le M}D_a(X).
\end{equation}
The minimum-index tie rule makes the estimator unambiguous and measurable. This is a finite-class minimum-distance construction; the use of density-comparison sets is related to the robust testing viewpoint in Chen, Gao, and Ren \cite{ChenGaoRen2016}. We prove the replacement-budget bound directly.

\begin{theorem}[Covering-modulus upper bound]\label{thm:upper}
Let $0<\delta<1$, and set
\begin{equation}\label{eq:upper-radius}
 t=\sqrt{\frac{\log(2M^2/\delta)}{2N}},\qquad
 u=2\eps+2t+3g(\eta).
\end{equation}
If $u<1$, then uniformly over $\theta\in K$ and all admissible adversaries,
\begin{equation}\label{eq:upper-prob}
 \PP_{\theta,A}\!\left\{\norm{\widehat\theta_F-\theta}_2
 >\om(g^{-1}(u))\right\}\le\delta.
\end{equation}
Consequently,
\begin{equation}\label{eq:upper-risk}
 \Risk(K,\Sigma)\le
 \min\{D^2,\ \om(g^{-1}(u))^2+D^2\delta\}.
\end{equation}
If $K$ is also star-shaped and $u\le3/4$, then
\begin{equation}\label{eq:upper-simple}
 \Risk(K,\Sigma)\le
 \min\{D^2,\ 49\om(\eps+t+\eta)^2+D^2\delta\}.
\end{equation}
\end{theorem}
\begin{proof}
The class $\mathcal A_F$ contains at most $M^2$ sets. Hoeffding's inequality \cite{Hoeffding1963} and a union bound imply that, with probability at least $1-\delta$ under the clean sample,
\begin{equation}\label{eq:empirical}
 \max_{A\in\mathcal A_F}|P_N^0(A)-P_\theta(A)|\le t.
\end{equation}
Changing at most $k$ observations changes each empirical probability by at most $\eps$. This is a pathwise statement, so on the same event, simultaneously for every sample-dependent attack,
\[
 \max_{A\in\mathcal A_F}|P_N^X(A)-P_\theta(A)|\le\eps+t.
\]
Choose $\theta_*\in F$ with $\dm(\theta,\theta_*)\le\eta$. The definition of total variation gives
\[
 D_*(X)\le\eps+t+g(\eta),\qquad D_{\widehat a}(X)\le D_*(X).
\]
The set comparing $P_{\widehat\theta_F}$ and $P_{\theta_*}$ belongs to the comparison class. Integrating on that set, and using the two discrepancies, yields
\[
 \TV(P_{\widehat\theta_F},P_{\theta_*})
 \le D_{\widehat a}(X)+D_*(X)
 \le2\eps+2t+2g(\eta).
\]
By the triangle inequality,
\[
 g(\dm(\widehat\theta_F,\theta))
 =\TV(P_{\widehat\theta_F},P_\theta)\le u.
\]
Inverting $g$ gives \eqref{eq:upper-prob}. Both the estimate and parameter belong to $K$, so the loss is at most $D^2$ even on the exceptional event. This proves \eqref{eq:upper-risk}.

To obtain \eqref{eq:upper-simple}, observe that $g'(r)=\phi(r/2)$. On $0\le r\le g^{-1}(3/4)$, the inverse satisfies $g^{-1}(z)\le(\,g^{-1}(3/4)/(3/4)\,)z<3.5z$ by convexity of $g^{-1}$. The numerical inequality follows, for example, from $\Phi(1.3)>7/8$, which gives $g^{-1}(3/4)<2.6$. Together with $3g(\eta)\le3\eta/\sqrt{2\pi}<2\eta$, this implies
\[
 g^{-1}(u)\le7(\eps+t+\eta).
\]
Apply Lemma~\ref{lem:scaling}.
\end{proof}

\begin{remark}[Computation and scope]
For $a\ne b$ the set $A_{ab}$ is a halfspace. If $r_{ab}=\dm(\theta_a,\theta_b)$, its probability under a third candidate $\theta_c$ is
\[
 P_{\theta_c}(A_{ab})=\Phi\!\left(
 \frac{(\theta_a-\theta_b)^\top\Sigma^{-1}
 (\theta_c-(\theta_a+\theta_b)/2)}{r_{ab}}\right).
\]
Thus the estimator is defined by finite sums and Gaussian distribution functions. This does not make it efficient when a fine net has exponentially many points. The upper bound is a global-net bound and can have an unnecessary logarithmic factor. The condition $u<1$ can also fail close to breakdown. Neither issue affects the line estimator studied next.
\end{remark}

\section{Sharp minimax rates on line segments}\label{sec:line}
Let $v\ne0$, $R\in[0,\infty]$, and
\[
 K_{v,R}=\{tv:|t|\le R\},\qquad q=v^\top\Sigma^{-1}v>0.
\]
When $R=\infty$ the constraint is the entire line. For each observed vector form the precision-weighted scalar projection
\begin{equation}\label{eq:scalar}
 Y_i=\frac{v^\top\Sigma^{-1}X_i}{q}.
\end{equation}
Its clean law is $\NN(t,1/q)$. Let $j_0=\lceil N/2\rceil$, let $Y_{(j_0)}$ be the order statistic of rank $j_0$, and set
\begin{equation}\label{eq:median-estimator}
 \widehat t=\Pi_{[-R,R]}(Y_{(j_0)}),\qquad \widehat\theta=v\widehat t.
\end{equation}
For $R=\infty$ the projection onto the interval is the identity. The median convention is fixed even when $N$ is even.

\begin{theorem}[Line-segment minimax rate]\label{thm:line}
There is a universal constant $C<\infty$ such that for all $N,k,v,R,\Sigma$ as above,
\begin{equation}\label{eq:line-rate}
 \frac1{96}\norm{v}_2^2\min\left\{R^2,\frac{\ps}{q}\right\}
 \le\Risk(K_{v,R},\Sigma)
 \le C\norm{v}_2^2\min\left\{R^2,\frac{\ps}{q}\right\}.
\end{equation}
The estimator \eqref{eq:median-estimator} attains the upper bound. This is a rate statement, not an exact minimax constant.
\end{theorem}
\begin{proof}
The modulus of this segment is exactly
\begin{equation}\label{eq:line-modulus}
 \omega_{K_{v,R},\Sigma}(r)=\norm{v}_2\min\{2R,r/\sqrt q\}.
\end{equation}
Apply Theorem~\ref{thm:modulus}; its lower bound is even slightly stronger than the one displayed in \eqref{eq:line-rate}.

For the upper bound, at most $k$ of the scalar observations in \eqref{eq:scalar} have been replaced. Let $Z_1,\ldots,Z_N$ denote the clean standardized scalar observations. The deterministic order-statistic comparison in Lemma~\ref{lem:median} implies
\[
 |Y_{(j_0)}-t|^2\le q^{-1}
 \max\{|Z_{(j_0-k)}|^2,|Z_{(j_0+k)}|^2\}.
\]
The expectation on the right is at most $C\ps/q$ by that lemma. Clipping cannot increase the distance to $t\in[-R,R]$. Moreover, the clipped error is at most $2R$, so its expected square is bounded by $\min\{4R^2,C\ps/q\}$. Multiply by $\norm{v}_2^2$ and absorb constants. When $R=0$ the claim is immediate; the argument without clipping covers $R=\infty$.
\end{proof}

\subsection{Interpretation of the contamination regimes}
If $\eps\le\eps_0<1/2$ for a fixed $\eps_0$, then $\ps\asymp_{\eps_0}N^{-1}+\eps^2$. If $N-2k$ is small, the logarithmic factor in \eqref{eq:psi} cannot be discarded. In particular, for odd $N$ and $k=(N-1)/2$, $\ps\asymp\log(eN)$. The worst contaminated median is then a clean extreme order statistic, explaining the logarithmic growth.

The scalar rate is not asserted to be new. It can also be inferred, up to constants, from the one-dimensional specialization of isotropic constrained results. Theorem~\ref{thm:line} provides a direct proof, an explicit covariance factor, and an implementable estimator under the exact replacement convention. The general-subspace reduction explains why no further information in the multivariate residual improves the minimax line risk.

\subsection{Why ordinary Euclidean projection may be inefficient}
For a unit direction $u$, the ordinary projection $u^\top X$ has clean variance $u^\top\Sigma u$. The precision-weighted projection has variance
\[
 \tau_u^2=(u^\top\Sigma^{-1}u)^{-1}\le u^\top\Sigma u,
\]
by Cauchy--Schwarz applied to $\Sigma^{1/2}u$ and $\Sigma^{-1/2}u$. Equality holds precisely when $u$ lies in an eigenspace of $\Sigma$.

For $d=2$, $u=(1,1)^\top/\sqrt2$, and $\Sigma=\operatorname{diag}(1,\lambda)$,
\begin{equation}\label{eq:gain}
 \tau_u^2=\frac{2\lambda}{1+\lambda},\qquad
 u^\top\Sigma u=\frac{1+\lambda}{2},\qquad
 \frac{u^\top\Sigma u}{\tau_u^2}=\frac{(1+\lambda)^2}{4\lambda}.
\end{equation}
As $\lambda\to\infty$, this ratio grows like $\lambda/4$. A covariance-blind projection can therefore lose an arbitrarily large factor even when the mean is known to lie on a single line.

\section{Sharp minimax risk on Euclidean balls in known subspaces}\label{sec:ball}

Suppose that the mean lies within distance \(R\) of a known point \(\theta_0\) in a known affine subspace. Let \(B\in\R^{d\times r}\) have orthonormal columns, \(r\ge1\), and put
\[
 K_R=\{\theta_0+B\beta:\norm{\beta}_2\le R\},\qquad
 V=(B^\top\Sigma^{-1}B)^{-1},\qquad m=N-2k .
\]
We allow \(R=\infty\) and write \(\lambda_{\star}=\lambda_{\max}(V)\). Recall that
\(\eps=k/N\) and \(\bs=\eps^2\log(e/(1-2\eps))\).

\begin{theorem}[Euclidean balls and full subspaces]\label{thm:ball}
There are universal constants \(0<c\le C<\infty\) such that, for every \(N\ge1\), \(0\le 2k<N\), positive-definite \(\Sigma\), and \(R\in[0,\infty]\),
\begin{equation}\label{eq:ballrate}
 c\,\min\!\left\{R^2,\frac{\tr(V)}{m}+\lambda_{\star}\bs\right\}
 \ \le\ \Risk(K_R,\Sigma)\
 \le\ C\,\min\!\left\{R^2,\frac{\tr(V)}{m}+\lambda_{\star}\bs\right\}.
\end{equation}
The constants are independent of the rank, the condition number, and the contamination fraction.
\end{theorem}

The trace is the sum of the directional variances. The contamination term involves only the largest eigenvalue. For \(k=0\) and \(R=\infty\), the exact risk is \(\tr(V)/N\). When \(V=\sigma^2I_r\), \eqref{eq:ballrate} recovers the isotropic rates for balls and for the full space in \cite[Section~2.1]{PengNeykov2026}. For general \(V\), we prove an isotropic upper bound on each spectral block and then add the block risks. In rank one the sampling term is consistent with Theorem~\ref{thm:line}. If $\eps\le1/4$ then $1/m\le 2/N$, and if $\eps>1/4$ then $1/m\le1\le16\bs$.

\subsection{An upper bound from directional medians}

\begin{lemma}[Isotropic estimate under arbitrary replacements]\label{lem:balliso}
For \(N\) independent clean observations with law \(\NN(\mu,I_s)\), \(s\ge1\), there is a measurable estimator with worst-case expected squared error at most
\[
 C\left(\frac{s}{m}+\bs\right)
\]
under \(k\) sample-dependent replacements.
\end{lemma}
\begin{proof}
Choose a \(1/2\)-net \(\mathcal U\) of the Euclidean unit sphere with at most \(5^s\) elements. Such a net is obtained from a maximal \(1/2\)-separated set by comparing volumes of balls of radius \(1/4\). In particular,
\(\norm{x}_2\le2\max_{u\in\mathcal U}|u^\top x|\).
For each \(u\), let \(M_u\) be the median of the projected observations, using the order statistic of rank \(\lceil N/2\rceil\). Set
\[
 F(x)=\max_{u\in\mathcal U}|u^\top x-M_u|,
 \qquad \Delta=F(\mu).
\]
Choose the minimum-norm minimizer $\widehat\mu$ of $F$. The net inequality implies $F(x)\ge\norm{x}_2/2-\max_u|M_u|$, so the minimizers form a nonempty compact convex set. This choice is measurable. Indeed, for each $\delta>0$ the unique minimizer of $F(x)+\delta\norm{x}_2^2$ depends continuously on the finite vector of medians, and these minimizers converge to the minimum-norm minimizer as $\delta\downarrow0$. The optimal value of $F$ can be computed by a linear program with two inequalities per direction. Since $F(\widehat\mu)\le\Delta$, the net inequality gives
\begin{equation}\label{eq:ballnet}
 \norm{\widehat\mu-\mu}_2\le4\Delta .
\end{equation}

Write \(h=\lceil m/2\rceil\) and let \(\overline\Phi\) be the standard normal upper tail. If the median in direction \(u\) deviates by more than \(t\ge0\), then at least \(h\) of the \emph{clean} projections lie beyond one of the thresholds \(u^\top\mu\pm t\) on the same side. Indeed, the required clean counts for the lower and upper tails are respectively \(\lceil N/2\rceil-k\) and \(N-\lceil N/2\rceil+1-k\), both at least \(h\). Thus, for every attack,
\begin{equation}\label{eq:balltail}
 \PP\bigl(|M_u-u^\top\mu|>t\bigr)
 \le 2\PP\{\operatorname{Bin}(N,\overline\Phi(t))\ge h\}
 \le 2\exp(-c_0mt^2),\qquad t\ge16\sqrt{\bs},
\end{equation}
where \(c_0>0\) is universal. We verify the second inequality. The binomial tail is bounded by
\((eN/h)^h\exp(-ht^2/2)\), by taking a union bound over all \(h\)-subsets. If \(\eps\ge1/4\), then
\(\log(eN/h)\le\log(2e/(1-2\eps))\le32\bs\le t^2/4\).
Since \(h\ge m/2\), this proves the claim in this range.

If \(\eps\le1/4\), then \(h/N\ge1/2-\eps\ge1/4\). For \(0\le t\le1\), the density \(\phi\) of the standard normal gives
\[
 h/N-\overline\Phi(t)\ge\phi(1)t-\eps\ge \tfrac12\phi(1)t
 \qquad(t\ge16\sqrt{\bs}),
\]
where \(\eps\le\sqrt{\bs}\). Hoeffding's inequality gives the asserted exponential bound. For \(1\le t\le4\), the gap is at least \(1/4-\overline\Phi(1)>0\). Hoeffding's inequality then gives \(\exp(-cN)\le\exp(-cmt^2/16)\) for some universal \(c>0\). For \(t\ge4\), use the subset bound with \(\log(eN/h)\le\log(4e)\le t^2/4\).

A union bound over \(\mathcal U\) gives \(\PP(\Delta^2>x)\le 2\cdot5^s e^{-c_0mx}\) for \(x\ge256\bs\). Integrating from
\(x_0=256\bs+\log(2\cdot5^s)/(c_0m)\) yields
\(\E\Delta^2\le x_0+1/(c_0m)\). Equation~\eqref{eq:ballnet} proves the lemma.
\end{proof}

\subsection{Spectral blocks and the upper bound}

By Theorem~\ref{thm:reduction}, it suffices to treat the ball in \(\R^r\) with covariance \(V\). Work in an orthonormal eigenbasis and denote its eigenvalues by \(\lambda_i\). For \(j\ge0\), set \(\ell_j=2^{-j}\lambda_{\star}\) and form the disjoint blocks
\[
 I_j=\{i:\ell_j/2<\lambda_i\le \ell_j\},\qquad s_j=|I_j|.
\]
Use only the nonempty blocks. Divide each coordinate in a block by \(\sqrt{\lambda_i}\), apply Lemma~\ref{lem:balliso}, then multiply back. Within that block the Euclidean squared error in the original units is at most \(\ell_j\) times the squared error in the whitened units. At most \(k\) of the block observations have changed, even when an attacker inspects all other blocks to decide which observations to replace. The clean-count comparison underlying \eqref{eq:balltail} holds for every such decision. Equivalently, for each fixed mean one can simulate the other clean blocks from their independent Gaussian marginals, run the full attack, and retain the block under consideration. This gives an admissible randomized block attack.

Squared errors add across orthogonal blocks. The two sums in the resulting risk bound satisfy
\[
 \sum_j s_j \ell_j\le2\tr(V),\qquad \sum_{j:s_j>0}\ell_j\le2\lambda_{\star}.
\]
We obtain \(C(\tr(V)/m+\lambda_{\star}\bs)\), with no factor for the number of distinct scales. For finite \(R\), Euclidean projection of the estimate onto the ball preserves the upper bound and caps squared error at \(4R^2\). This proves the upper half of \eqref{eq:ballrate}.

\subsection{Lower bounds from the effective sample size and the noisiest direction}

We use the posterior symmetrization of \cite[Lemma~2.1]{PengNeykov2026}. For completeness the following version makes its covariance dependence explicit. For a prior \(\pi\) with finite support in the reduced parameter set, let \(D_m(\pi,V)\) denote the Bayes squared error for \(m\) independent, clean observations with covariance \(V\). Then
\begin{equation}\label{eq:ballbayes}
 \Risk(K_R,\Sigma)\ge\tfrac12D_m(\pi,V).
\end{equation}
To see this, first draw a block \(Z\) of \(m\) clean observations from the prior predictive law. Conditional on \(Z\), draw \(\beta_0,\beta_1\) independently from the posterior. For \(a=0,1\), draw two independent clean blocks \(U_a,W_a\) of size \(k\) under \(\beta_a\), independently across \(a\) given \(Z,\beta_0,\beta_1\). Under parameter \(\beta_a\), the sample \((Z,U_a,W_a)\) has the usual clean conditional law. Both samples can produce the same observed data
\[
 Y=(Z,U_0,W_1).
\]
Starting from sample 0, draw the alternative parameter from the posterior given \(Z\) and replace the last block. Starting from sample 1, use the same rule for the middle block. Each rule replaces at most \(k\) observations and can be implemented from its own clean sample and independent randomness. Use the same estimator randomness for both worlds. The average of their squared errors is at least \(\norm{\beta_0-\beta_1}_2^2/4\). Its expectation is bounded above by the worst-case risk, while
\(\E\norm{\beta_0-\beta_1}_2^2=2D_m(\pi,V)\) by conditional independence. This proves \eqref{eq:ballbayes}.

For \(R>0\), take the prior \(\beta_i=\pm a_i\) with independent, equiprobable signs, where
\[
 a_i^2=\lambda_i\min\!\left\{\frac1m,\frac{R^2}{\tr(V)}\right\}.
\]
Every support point lies in the ball, and \(a_i\sqrt{m/\lambda_i}\le1\). Under this prior, observations in other coordinates provide no information about the \(i\)-th sign. Its optimal testing error from \(m\) clean measurements is \(\Phi(-a_i\sqrt{m/\lambda_i})\ge\Phi(-1)\), by the Gaussian likelihood ratio. A wrong estimated sign costs at least \(a_i^2\) in squared error (fix either convention at zero). Summing and using \eqref{eq:ballbayes} gives
\[
 \Risk(K_R,\Sigma)\ge\frac{\Phi(-1)}2
 \min\!\left\{R^2,\frac{\tr(V)}m\right\}.
\]
Finally restrict to the segment of radius \(R\) along a unit eigenvector with eigenvalue \(\lambda_{\star}\) in the reduced space. Theorem~\ref{thm:line} gives a lower bound \(c\min\{R^2,\lambda_{\star}\bs\}\). For $S,A,D\ge0$, the larger of $\min(S,A)$ and $\min(S,D)$ is at least $\tfrac12\min(S,A+D)$. The coefficient on the trace term is $\Phi(-1)/2>1/96$, and Theorem~\ref{thm:line} supplies $1/96$ on the diameter. Thus $c=1/192$ is admissible in \eqref{eq:ballrate}. The argument covers the full subspace by setting \(R=\infty\), and \(R=0\) has zero risk. This completes the proof of Theorem~\ref{thm:ball}.

\subsection{Bounding the dimension of the computational blocks}

The cost of directional medians depends on the dimension of the block onto which observations are projected. This dimension can be chosen in advance. Let $r_{\mathrm{eff}}(V)=\tr(V)/\lambda_\star$ denote the effective rank of the reduced covariance.

\begin{corollary}[Blocks of dimension at most $q$]\label{cor:small-blocks}
Under the assumptions of Theorem~\ref{thm:ball}, for every integer $1\le q\le r$ there is an estimator $\widehat\theta_q$ using blocks of dimension at most $q$ such that
\begin{equation}\label{eq:small-block-rate}
 \sup_{\theta\in K_R}\sup_A \E_{\theta,A}\norm{\widehat\theta_q-\theta}_2^2
 \le C\min\!\left\{R^2,\,
 \frac{\tr(V)}{m}+\lambda_\star\bs+\frac{\tr(V)}{q}\,\bs\right\},
\end{equation}
where $C$ is universal and $A$ ranges over admissible attacks. The estimator thus attains the minimax rate in Theorem~\ref{thm:ball} whenever $r_{\mathrm{eff}}(V)\le q$ or $m\bs\le q$.
\end{corollary}

\begin{proof}
Split each nonempty spectral block $I_j$ into $\lceil s_j/q\rceil$ subblocks, each of size $q$ except possibly the last. Whiten each subblock, apply Lemma~\ref{lem:balliso}, and restore the original units. A subblock of size $s$ contributes at most $C\ell_j(s/m+\bs)$, even if the replaced indices depend on the entire sample, by the uniform clean count in~\eqref{eq:balltail}. Squared errors add by orthogonality. For the sampling term, $\sum_j\ell_j s_j\le 2\tr(V)$. For the contamination term,
\[
 \sum_{j:s_j>0}\ell_j\left\lceil s_j/q\right\rceil
 \le \sum_{j:s_j>0}\ell_j+\frac1q\sum_j\ell_j s_j
 \le 2\lambda_\star+\frac{2\tr(V)}q .
\]
For finite $R$, projection onto the ball reduces the distance to $\theta$ and caps its square at $4R^2$. This proves~\eqref{eq:small-block-rate}, including $R=0$. The last term is at most $\lambda_\star\bs$ if $r_{\mathrm{eff}}(V)\le q$, and at most $\tr(V)/m$ if $m\bs\le q$. The lower bound in Theorem~\ref{thm:ball} completes the argument.
\end{proof}

\paragraph{Projection count and linear program sizes.}
In a subblock of dimension $s$, an explicit net consists of the directions $z/\norm{z}_2$ for $z\in\mathbb Z^s$ with $0<\sum_i|z_i|\le3s$. For any unit vector $u$, round the coordinates of $2\sqrt{s}\,u$ to the nearest integers. The resulting $z$ satisfies $\sum_i|z_i|\le 2s+s/2$ and $\norm{z/(2\sqrt{s})-u}_2\le 1/4$. It is nonzero and its normalization is within $1/2$ of $u$. Counting signs and absolute values gives at most $2^s\binom{4s}{s}\le32^s$ vectors. They can be enumerated one coordinate at a time subject to the remaining budget. Replacing $5^s$ by $32^s$ in the union bound of Lemma~\ref{lem:balliso} affects only the universal constant.

Once the reduced observations are in the eigenbasis and whitened in each subblock, the procedure computes at most $r\,32^q$ medians of $N$ projections. Each subblock needs a linear program in $s+1$ variables with at most $2\cdot32^s$ inequalities. Every minimizer satisfies~\eqref{eq:ballnet}. For fixed $q$, one may enumerate vertices and break ties between optimal vertices lexicographically. The optimal face is nonempty and bounded by the net inequality, so it contains a vertex. This procedure takes polynomially many arithmetic operations and comparisons in $N,r$ for fixed $q$. When $q=O(\log(2+N+r))$, the number of directions and the linear program sizes are polynomial. These counts concern the reduced input and exclude bit costs for eigendecomposition or finite-precision arithmetic.

For example, a sensor may have $r=100$ directions with $\tr(V)\le4\lambda_\star$. Choosing $q=4$ then suffices to attain the rate in Theorem~\ref{thm:ball} throughout $2k<N$. The criterion is sufficient. In this example, with effective rank bounded by four, $q=1$ also gives the same order up to a constant factor. Bound~\eqref{eq:small-block-rate} quantifies the extra cost as effective rank and the contamination budget grow.

\section{Further examples and limitations}\label{sec:examples}
\subsection{Finite unions of segments}
Consider the compact star-shaped, generally nonconvex set
\begin{equation}\label{eq:union}
 K=\bigcup_{j=1}^J\{t u_j:|t|\le R_j\},\qquad
 \norm{u_j}_2=1,\quad 0<R_j<\infty.
\end{equation}
Write $q_j=u_j^\top\Sigma^{-1}u_j$. A uniform scalar grid on each segment gives an $\eta$-net with cardinality at most
\begin{equation}\label{eq:union-cover}
 M\le\sum_{j=1}^J\left(1+\left\lceil\frac{2R_j\sqrt{q_j}}{\eta}\right\rceil\right).
\end{equation}
Indeed, neighbouring scalar grid points can be spaced at most $\eta/\sqrt{q_j}$ apart, so every point of that segment is within Mahalanobis distance $\eta$ of a grid point. Duplicate grid points may be discarded.

Theorem~\ref{thm:upper} applies with \eqref{eq:union-cover}. Restriction to any individual branch gives the lower bound
\begin{equation}\label{eq:union-lower}
 \Risk(K,\Sigma)\ge\frac1{96}\max_{1\le j\le J}
 \min\{R_j^2,\ps/q_j\}.
\end{equation}
This lower bound need not include the cost of identifying the branch. Proposition~\ref{prop:fano} can add such a cost when many branches remain Euclidean-separated within a small Mahalanobis ball.

There is also an exact expression for the secant directional variance. Let $B_{ij}$ be any orthonormal basis matrix for $\spanop(u_i,u_j)$, using one column if the directions are collinear. Then
\begin{equation}\label{eq:union-Lambda}
 \Lambda(K,\Sigma)=\max_{i,j}
 \lambda_{\max}\left((B_{ij}^\top\Sigma^{-1}B_{ij})^{-1}\right).
\end{equation}
To prove this, every secant belongs to one of the two-direction subspaces, giving the upper inequality. Conversely, any vector in $\spanop(u_i,u_j)$ can be scaled to a difference of points on the two segments because both radii are positive and each segment is symmetric. The Rayleigh quotient is unchanged by scaling. Maximizing it on the subspace gives the right-hand side. This expression involves at most two-dimensional restricted precision matrices even when the ambient covariance is large.

\subsection{Comparison with coordinatewise medians}
On $K=B\R^r$, diagonalize the reduced covariance $V$ and apply a scalar median to each coordinate. Lemma~\ref{lem:median} bounds the resulting risk by $C\,\tr(V)(N^{-1}+\bs)$. This can charge the contamination term to the entire trace. The estimator in Theorem~\ref{thm:ball} reduces that coefficient to $\lambda_{\max}(V)$, while its sampling term uses $N-2k$. If the eigenvalues are comparable and the rank is large, the two contamination coefficients can differ by a factor of order $r$.

\subsection{A basic obstruction to an overly simple formula}
A simple example shows why the lower bound \eqref{eq:main-lower} can be loose for a star-shaped set. When $k=0$, $K=\R^d$, and $\Sigma=I_d$, the squared modulus at radius $N^{-1/2}$ is $1/N$, while the exact risk is $d/N$. The diameter is infinite in this example. The factor $d$ reflects the number of directions in which the mean must be estimated. Any proposed sharp general theorem must reconcile this complexity with both the testing and loss metrics, rather than merely replace an isotropic variance by an eigenvalue.

\section{Numerical illustrations and Gaussian experiments}\label{sec:numerical}
We study Gaussian mean estimation with known covariance and a known constraint set. After deterministic calculations illustrating the rate and the effect of sample size, Section~\ref{sec:disk-attack} compares four estimators on the same contaminated samples in a subspace. The disk experiment and the scalar simulations complete the comparison.

\subsection{A disk with fixed total noise}\label{sec:disk-benchmark}

Consider $N=100$ observations in the plane. The mean lies in a disk
of radius $R$ centred at the origin. Compare two diagonal covariance
matrices with the same trace, $8$, and eigenvalues $(4,4)$ or $(7,1)$.
For a replacement budget $k$, put $m=100-2k$ and let $L$ be the larger
eigenvalue. The entries below evaluate
\[
 A=\frac{8}{m},\qquad
 D=L\left(\frac{k}{100}\right)^2\!\left(1+\log\frac{100}{m}\right),
 \qquad T=\min\{R^2,A+D\}.
\]
Theorem~\ref{thm:ball} bounds the minimax squared error above and below
by universal multiples of $T$. The table gives the rate expression
itself to three decimal places.

\begin{table}[H]
\centering\small
\caption{Disk rate under two noise spectra with trace eight. $A$ is the sampling term, $D$ the contamination term, and $T$ the radius-capped rate.}\label{tab:diskrate}
\begin{tabular}{@{}crrrrrr@{}}
\toprule
Spectrum & $R$ & $k$ & $m$ & $A$ & $D$ & $T$\\
\midrule
$(7,1)$ & 2   &  0 & 100 & 0.080 & 0.000 & 0.080\\
$(4,4)$ & 2   & 20 &  60 & 0.133 & 0.242 & 0.375\\
$(7,1)$ & 2   & 20 &  60 & 0.133 & 0.423 & 0.556\\
$(7,1)$ & 0.5 & 20 &  60 & 0.133 & 0.423 & 0.250\\
$(7,1)$ & 2   & 49 &   2 & 4.000 & 8.256 & 4.000\\
\bottomrule
\end{tabular}
\end{table}

At $k=20$, changing the spectrum from $(4,4)$ to $(7,1)$ leaves $A$
unchanged and multiplies $D$ by $7/4$. Reducing the radius to $0.5$
caps the expression at $0.25$. When $k=49$ and $R=2$, the uncapped
sum reaches $12.256$. Returning the centre of the disk gives squared error
at most $4$ for every admissible mean.

\begin{figure}[htbp]
\centering
\includegraphics[width=.97\linewidth]{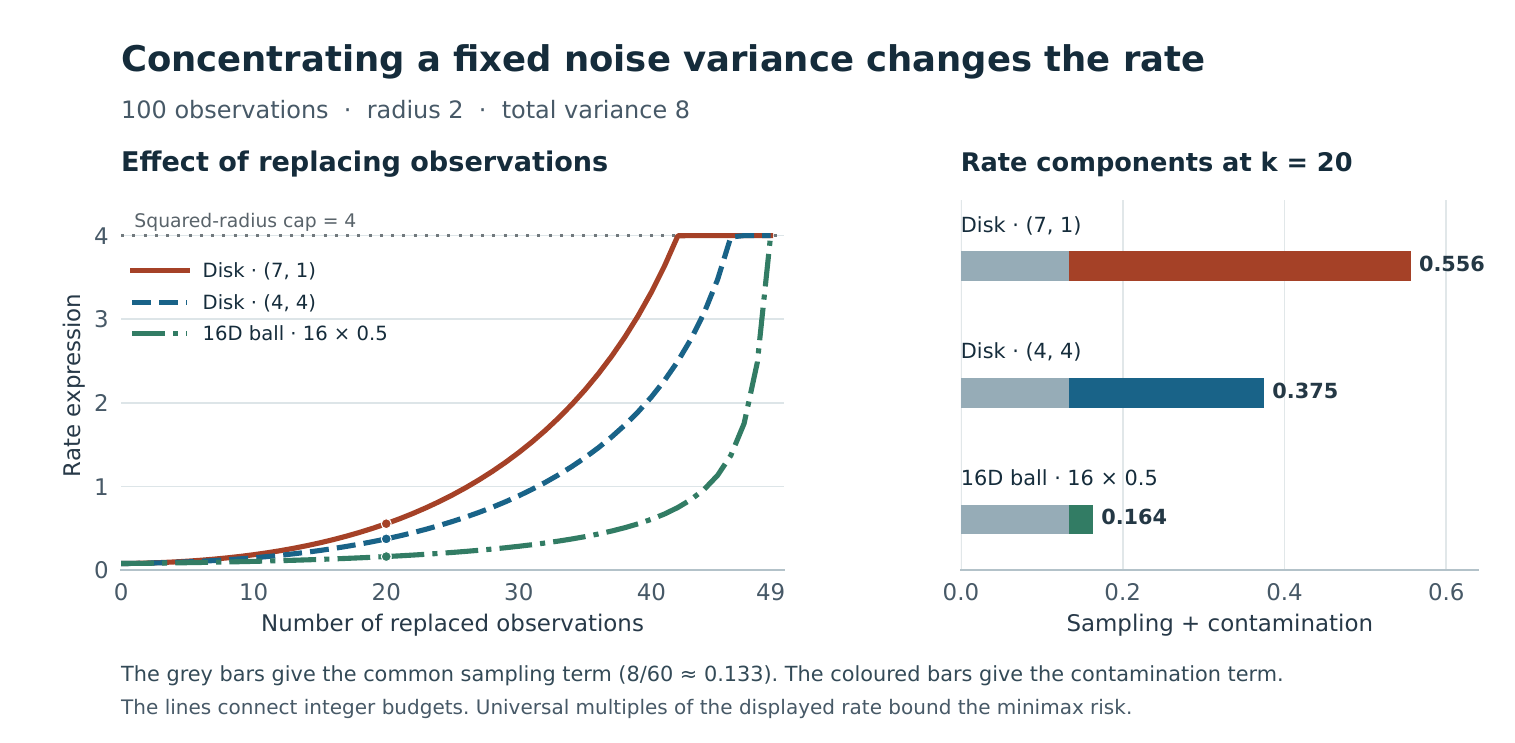}
\caption{Rate expression in Theorem~\ref{thm:ball} for $N=100$, $R=2$, and three spectra with trace eight. The horizontal line marks the cap $R^2$.}\label{fig:ball-rate}
\end{figure}

Figure~\ref{fig:ball-rate} compares the disks with a sixteen-dimensional ball of the same radius and total variance. Spreading the variance evenly over sixteen directions reduces $L$ to $0.5$. At $k=20$, this gives $T\simeq0.164$, compared with $0.375$ and $0.556$ for the two disks.

\subsection{Effect of sample size at a fixed contamination fraction}\label{sec:sample-size}
Fix the disk of radius $R=2$ with spectrum $(7,1)$ from Section~\ref{sec:disk-benchmark}. Suppose that the fraction of replaced readings stays at $10\%$. Whenever the sample size is a multiple of ten, $k=N/10$ and $m=0.8N$. The sampling term is then $A_N=10/N$. The contamination term is constant,
\[
 D=7(0.1)^2\log(e/0.8)\simeq0.08562 .
\]
The cap $R^2=4$ is inactive at the sample sizes in Table~\ref{tab:sample-size}.

\begin{table}[H]
\centering\small
\caption{Effect of sample size at a fixed replacement fraction. The last column gives the rate expression before multiplication by the constants in Theorem~\ref{thm:ball}.}\label{tab:sample-size}
\begin{tabular}{@{}rrrrr@{}}
\toprule
Readings $N$ & Replacements $k$ & Sampling $A_N$ & Contamination $D$ & $T_N$\\
\midrule
100 & 10 & 0.1000 & 0.0856 & 0.1856\\
200 & 20 & 0.0500 & 0.0856 & 0.1356\\
400 & 40 & 0.0250 & 0.0856 & 0.1106\\
\bottomrule
\end{tabular}
\end{table}

Going from 100 to 200 readings halves $A_N$ and reduces $T_N$ by about $27\%$. The two terms are equal at $N\simeq117$. Starting at $N=120$, the first admissible sample size above that threshold, the contamination term dominates. Increasing $N$ further brings $T_N$ closer to $0.08562$. For example, to bring \emph{the rate expression} down to $0.15$ or less requires $10/N\le0.15-D$, or at least 160 readings when $N$ is a multiple of ten. These sample sizes refer to $T_N$. Theorem~\ref{thm:ball} bounds the minimax risk by universal multiples of that quantity. If the absolute budget $k$ stays fixed, the fraction $k/N$ falls and the contamination term also decreases.

\subsection{Gaussian comparison on a ball in a known subspace}\label{sec:disk-attack}
Consider the subspace $\mathbb R^4\times\{0\}$ of $\mathbb R^5$. The target is $(\beta,0)$, with $\beta=(0.8,-0.4,0.2,-0.1)$ in a ball of radius $R=3$ centred at the origin. For each observation we draw independent $Y\sim\mathcal N(\beta,V)$ and $W\sim\mathcal N(0,1)$ and observe $X=(Y+hW,W)$, where $h=(0.55,-0.30,0.20,0.10)$. The ambient covariance is known. Precision-weighted reduction gives $L=(I_4,-h)$ and $LX=Y$. We compare three diagonal covariance matrices $V$ of trace eight with spectra $(2,2,2,2)$, $(3,3,1,1)$ and $(4,3,0.75,0.25)$.

For each sample of size $N=101$, the attack selects the $k$ smallest projections of $V^{-1/2}(Y-\beta)$ on a unit vector $u$, with $k\in\{0,20,45\}$. It replaces the corresponding ambient rows, preserving their final coordinate $W$, so their new reduced coordinates are $\beta+20V^{1/2}u$. The axial attack uses $u=(1,0,0,0)$ and the diagonal attack uses $u=(1,1,1,1)/2$. The mean, coordinatewise median and geometric median, which minimizes the sum of Euclidean distances, are calculated on the reduced observations. The estimator of Corollary~\ref{cor:small-blocks} uses spectral blocks of dimension at most two. After whitening, it takes the scalar median in dimension one and solves the directional-median program on 16 directions in dimension two. All four estimates are projected onto the same ball in the original units.

For $q=2$, the three spectra have effective ranks $4$, $8/3$ and $2$, respectively. The third therefore satisfies the criterion $r_{\mathrm{eff}}(V)\le q$ in Corollary~\ref{cor:small-blocks} at every admissible budget. For $k=0,20,45$, the respective values of $m\bs$ are $0$, $3.60$ and $7.03$. The second criterion, $m\bs\le q$, thus covers all three spectra at zero budget. Moreover, $\tr(V)/q\le 2\lambda_\star$ for each of these spectra. The additional term $\tr(V)\bs/q$ in bound~\eqref{eq:small-block-rate} is therefore at most $2\lambda_\star\bs$. For each of the three spectra and every budget satisfying $2k<N$, the block estimator thus attains the rate of Theorem~\ref{thm:ball} up to universal constants.

\begin{figure}[htbp]
\centering
\includegraphics[width=\linewidth]{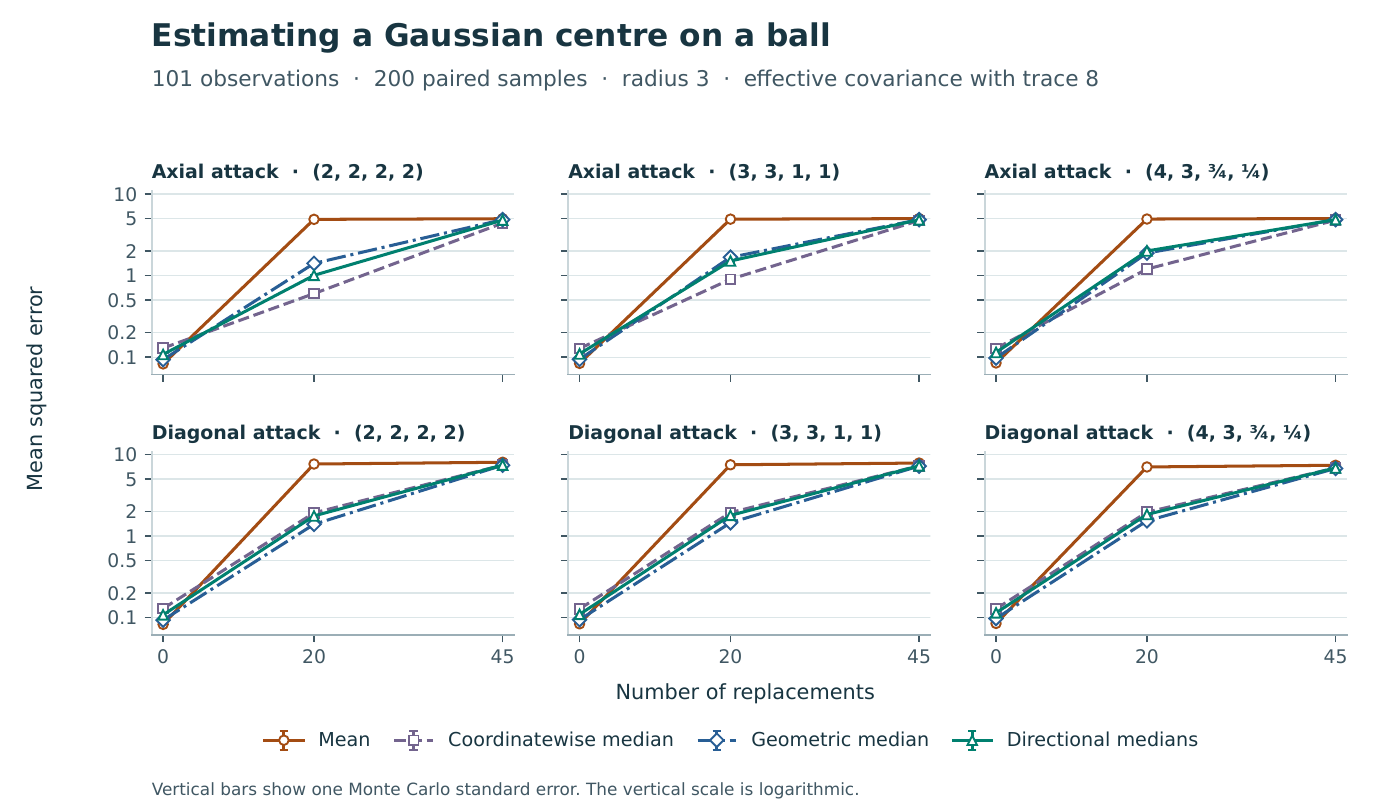}
\caption{Mean squared error over 200 independent replicates for a fixed parameter value and attack. Each column corresponds to one reduced covariance spectrum. The two attacks coincide at $k=0$.}\label{fig:gauss-study}
\end{figure}

Figure~\ref{fig:gauss-study} compares the four methods. For the last spectrum and $k=20$, the mean squared errors of the mean, coordinatewise median, geometric median and directional medians are $4.921$, $1.201$, $1.885$ and $1.999$, respectively, under the axial attack. They are $7.009$, $1.959$, $1.534$ and $1.835$ under the diagonal attack. The paired loss difference between the directional and coordinatewise medians is therefore $+0.798$ under the axial attack (95\% Monte Carlo interval from $0.748$ to $0.849$) and $-0.124$ under the diagonal attack (from $-0.172$ to $-0.076$). The geometric median has the smallest average loss in the latter configuration. The pointwise intervals use the paired loss differences and a $t$ quantile with 199 degrees of freedom.

The 200 Gaussian samples are generated independently (seed 241127). Within each replicate, configurations and methods reuse the same underlying normal variables. The full table contains $200\times3\times3\times2\times4=14{,}400$ paired losses, including both copies of the uncontaminated result at $k=0$. On the machine used, the median fitting times, excluding shared sample generation and reduction, were approximately $0.08$, $0.19$, $4.36$ and $10.55$ milliseconds in the order in which the methods are listed above. Empirical risks refer to the selected parameters and the two attacks. The uniform guarantees of Theorem~\ref{thm:ball} and Corollary~\ref{cor:small-blocks} are established by their proofs.

\paragraph{Two-dimensional disk check.}
Take $N=101$, $R=2$, $\theta=(0.8,-0.4)$, and $\Sigma=\operatorname{diag}(4,3)$. The two eigenvalues lie in one spectral block. Use the 16 unit vectors at equally spaced angles around the circle, which form a $1/2$-net. For each budget, the adversary ranks the clean, whitened observations by their projection on $u=(1,1)/\sqrt{2}$ and replaces the $k$ smallest by $\Sigma^{-1/2}\theta+20u$. Both estimators receive the same attacked sample. For the first, solve the directional-median linear program in Section~\ref{sec:ball}, return to the original coordinates, and project onto the disk. For the second, project the sample mean onto the same disk. Any optimal solution of the linear program satisfies \eqref{eq:ballnet}. The simulation uses the optimal solution returned by the solver.

\begin{table}[H]
\centering\small
\caption{Mean squared Euclidean error on the disk over 1,000 independent samples. Parentheses give Monte Carlo standard errors. The clean samples are shared across budgets and estimators.}\label{tab:diskmc}
\begin{tabular}{@{}rcc@{}}
\toprule
$k$ & Projected directional median estimate & Projected sample mean\\
\midrule
0  & 0.0969 (0.0030) & 0.0724 (0.0023)\\
20 & 1.6116 (0.0152) & 3.1076 (0.0020)\\
45 & 2.8580 (0.0067) & 3.2768 (0.0008)\\
\bottomrule
\end{tabular}
\end{table}
At $k=0$ the sample mean has lower observed error. At $k=20$, its error is nearly twice that of the directional-median estimate. Both errors increase at $k=45$. These values describe the chosen $\theta$ and attack. The two-sided worst-case guarantee in Theorem~\ref{thm:ball} follows from the proof. Appendix~\ref{app:implementation} contains the simulation code.

The remaining Monte Carlo tables use seed $20261107$. Repeating the original calculation with NumPy~2.3.5 and SciPy~1.18.1 reproduces every displayed entry in Tables~\ref{tab:scalar} and~\ref{tab:anisotropy}.

\subsection{The worst attack on a scalar median}
Throughout this subsection $j_0=\lceil N/2\rceil$ denotes the median rank. For a fixed clean sample, the attainable interval of the median after at most $k$ replacements is
\[
 [X^0_{(j_0-k)},X^0_{(j_0+k)}].
\]
The upper endpoint is attained by replacing the $k$ smallest observations by values above the clean maximum; the lower endpoint is attained by the reverse construction. Choosing the endpoint farther from the true mean realizes the pointwise worst squared loss. Therefore, for a sample from the standard normal distribution, the exact worst-attack risk of the median is
\begin{equation}\label{eq:simulation-risk}
 \E\max\{|Z_{(j_0-k)}|^2,|Z_{(j_0+k)}|^2\}.
\end{equation}
This is the risk of a specified estimator, \emph{not} the minimax risk over all estimators. The simulation averages \eqref{eq:simulation-risk} over $30\,000$ independent samples with $N=201$. The same samples are reused across budgets, so rows are correlated.

\begin{table}[htbp]
\centering\small
\caption{Worst-attack median risk at $N=201$. MC SE denotes the Monte Carlo standard error. The final column compares risk to the rate scale, not to an exact minimax constant.}\label{tab:scalar}
\begin{tabular}{rrrrrr}
\toprule
$k$ & $\eps$ & $\ps$ & Median risk & MC SE & Risk$/\ps$\\
\midrule
0 & 0.0000 & 0.00498 & 0.00776 & 0.00006 & 1.559 \\
10 & 0.0498 & 0.00771 & 0.04019 & 0.00014 & 5.213 \\
20 & 0.0995 & 0.01707 & 0.10404 & 0.00024 & 6.094 \\
50 & 0.2488 & 0.10944 & 0.54095 & 0.00062 & 4.943 \\
80 & 0.3980 & 0.41522 & 1.80327 & 0.00152 & 4.343 \\
95 & 0.4726 & 0.87739 & 4.10315 & 0.00368 & 4.677 \\
100 & 0.4975 & 1.56516 & 8.96960 & 0.01356 & 5.731 \\
\bottomrule
\end{tabular}
\end{table}
The estimates are compatible with the uniform comparison in Lemma~\ref{lem:median}. In particular, the last row is near breakdown and differs substantially from the small-contamination approximation $N^{-1}+\eps^2$. The numerical ratios do not establish universal constants beyond the tested grid; the proof supplies that conclusion.

\subsection{The effect of precision weighting}
We next generate $15\,000$ independent bivariate samples for each covariance in \eqref{eq:gain}, with $N=201$, $k=20$, and mean zero. Standardized Gaussian draws are shared across covariance values. For each estimator separately, the endpoint formula gives an attainable worst-case attack. Thus the two risks compare estimator-specific worst attacks; they are not measurements under a single common attacked sample.

\begin{table}[htbp]
\centering\scriptsize
\caption{Precision-weighted versus ordinary projection medians. $R_{\rm eff}$ and $R_{\rm ord}$ are simulated squared-error risks, with their MC SEs. $G$ is the exact variance ratio in \eqref{eq:gain}.}\label{tab:anisotropy}
\begin{tabular}{rrrrrrrr}
\toprule
$\lambda$ & $\tau_u^2$ & $R_{\rm eff}$ & SE & $R_{\rm ord}$ & SE & $G$ & $R_{\rm ord}/R_{\rm eff}$\\
\midrule
1 & 1.000 & 0.1038 & 0.0003 & 0.1038 & 0.0003 & 1.000 & 1.000 \\
4 & 1.600 & 0.1668 & 0.0005 & 0.2598 & 0.0008 & 1.562 & 1.558 \\
25 & 1.923 & 0.2007 & 0.0006 & 1.3501 & 0.0043 & 6.760 & 6.727 \\
100 & 1.980 & 0.2061 & 0.0007 & 5.2344 & 0.0167 & 25.503 & 25.392 \\
1000 & 1.998 & 0.2081 & 0.0007 & 51.8956 & 0.1655 & 250.500 & 249.354 \\
\bottomrule
\end{tabular}
\end{table}
By scale equivariance, the ratio of the population risks of the two medians under their respective worst attacks is exactly $G$, not merely asymptotically equal to $G$. The observed ratios fluctuate around this value. For ill-conditioned covariance matrices, the gain comes from using the precision matrix to project onto the known line.

\subsection{Algebraic checks and their limits}
For $100$ randomly generated positive-definite covariance matrices and orthonormal subspace bases, the script checks $LB=I$, $L\Sigma L^\top=V$, the vanishing cross covariance, and positive semidefiniteness of $S$. The largest identity residual in the reported run was less than $5\times10^{-14}$; the most negative residual-covariance eigenvalue was approximately $-1.6\times10^{-14}$, within floating-point error. The binomial overlap and normal-quantile inequalities also held at every point on the test grid.

\section{Discussion}\label{sec:discussion}
For a ball in a known affine subspace, the effect of the subspace orientation is captured by $V=(B^\top\Sigma^{-1}B)^{-1}$. Under all admissible replacement budgets, the error attributable to sampling scales with $\tr(V)/(N-2k)$, while the additional contamination term scales with $\lambda_{\max}(V)\bs$. Capping their sum at the squared radius gives the minimax rate. On a segment, one can attain the rate by taking the median of the precision-weighted observations and projecting it onto the segment.

The directional-net construction in Section~\ref{sec:ball} controls expected squared loss uniformly up to breakdown. The number of projection directions can grow exponentially with the largest spectral block dimension. Corollary~\ref{cor:small-blocks} limits the dimension of the blocks used for computation while preserving the rate when either the effective rank or $m\bs$ is small enough. Our analysis does not establish whether a polynomial-time algorithm attains this rate for all spectra and replacement budgets.

For arbitrary star-shaped constraints, the two-metric modulus and the finite-net estimator yield bounds whose orders can differ. Unions of segments illustrate the additional cost of identifying a direction. Other questions include the effect of estimating the covariance or the supporting subspace, both of which are assumed known in this paper.

\appendix
\section{A normal-quantile comparison}\label{app:quantile}
\begin{lemma}\label{lem:quantile}
For $0<u\le1/4$, writing $z=\Phi^{-1}(1-u)$,
\begin{equation}\label{eq:quantile}
 \frac1{13}\log(e/u)\le z^2\le2\log(1/u).
\end{equation}
\end{lemma}
\begin{proof}
The Gaussian moment generating function and Markov's inequality give $\PP(Z\ge z)\le e^{-z^2/2}$ for $z\ge0$. This proves the upper bound. Also $z>1/2$, because
\[
 \Phi(1/2)\le\tfrac12+\tfrac12\phi(0)<\tfrac34.
\]
Integrating the density only on $[z,z+1]$ gives
\[
 u\ge\phi(z+1)=(2\pi)^{-1/2}e^{-(z+1)^2/2}.
\]
Since $(z+1)^2/2\le z^2+1$,
\[
 \log(e/u)\le z^2+2+\tfrac12\log(2\pi)\le13z^2.
\]
The last inequality uses $z^2>1/4$ and $2+\frac12\log(2\pi)<3$. This proves the lower bound.
\end{proof}

\section{A median bound valid up to breakdown}\label{app:median}
\begin{lemma}[Order statistics under replacement]\label{lem:median}
Let $Z_1,\ldots,Z_N$ be independent standard normal variables, let $j_0=\lceil N/2\rceil$, and let $0\le k<N/2$ be an integer. Define
\[
 W=\max\{|Z_{(j_0-k)}|,|Z_{(j_0+k)}|\}.
\]
Every sample obtained by replacing at most $k$ observations has its median of rank $j_0$ between $Z_{(j_0-k)}$ and $Z_{(j_0+k)}$. Moreover, there is a universal constant $C$ such that
\begin{equation}\label{eq:median-moment}
 \E W^2\le C\left(\frac1N+\eps^2\log\frac{e}{1-2\eps}\right).
\end{equation}
\end{lemma}
\begin{proof}
The deterministic comparison follows from counting observations below and above each order statistic. Equivalently, changing $k$ observations changes every empirical distribution function value by at most $k/N$. The indices are valid because $2k<N$.

Put
\[
 r=\min\{j_0-k,N-j_0-k+1\}\ge N/2-k\ge1/2.
\]
In fact $r$ is a positive integer. If $W>t$ for $t\ge0$, either at least $j_0-k$ observations are below $-t$, or at least $N-j_0-k+1$ are above $t$. Each tail count is binomial with success probability $\overline\Phi(t)$. Thus, whenever $\Phi(t)-1/2>\eps$, Hoeffding's inequality yields
\begin{equation}\label{eq:median-hoeffding}
 \PP(W>t)\le2\exp\{-2N(\Phi(t)-1/2-\eps)^2\}.
\end{equation}
A second bound, useful in the far tail, follows by a union bound over subsets of $r$ exceedances:
\begin{equation}\label{eq:median-fartail}
 \PP(W>t)\le2\binom Nr\overline\Phi(t)^r
 \le2\exp\{r\log(eN/r)-rt^2/2\}.
\end{equation}
We used $\binom Nr\le(eN/r)^r$ and the normal Chernoff bound.

First consider all contamination levels without seeking a sharp small-$\eps$ bound. Let $a^2=4\log(eN/r)$. For $t\ge a$, \eqref{eq:median-fartail} is at most $2e^{-rt^2/4}$. Tail integration gives
\begin{align}
 \E W^2
 &=\int_0^\infty\PP(W^2>s)\,ds\\
 &\le4\log(eN/r)+\frac8r e^{-r\log(eN/r)}
 \le12\log(eN/r)\\
 &\le12\log\frac{2e}{1-2\eps}.\label{eq:median-crude}
\end{align}
For $\eps\ge1/8$, the last expression is at most a universal multiple of $\eps^2\log(e/(1-2\eps))$. This proves the desired result for that regime.

Now assume $0\le\eps\le1/8$. For $0\le t\le2$, the decreasing normal density implies that $(\Phi(t)-1/2)/t$ is decreasing. Also $\Phi(2)-1/2>2/5$, for instance by the elementary Mills upper bound $\overline\Phi(2)\le\phi(2)/2$. Hence
\[
 \Phi(t)-1/2\ge t/5,\qquad0\le t\le2.
\]
Set $t_0=10\eps\le5/4$. For $t_0\le t\le2$, \eqref{eq:median-hoeffding} gives
\[
 \PP(W>t)\le2e^{-Nt^2/50}.
\]
The contribution to $\E W^2$ from $s\le4$ is therefore at most
\[
 t_0^2+\int_{t_0^2}^4 2e^{-Ns/50}\,ds
 \le100\eps^2+100/N.
\]
For $2\le t\le3$, monotonicity and \eqref{eq:median-hoeffding} at $t=2$ bound the remaining contribution by $10e^{-121N/800}$, which is at most $C/N$.

Finally, $r\ge3N/8$, and $\log(eN/r)\le\log(8e/3)<9/4$. For $t\ge3$, \eqref{eq:median-fartail} is bounded by $2e^{-rt^2/4}\le2e^{-3Nt^2/32}$. Its integrated contribution is at most $64/(3N)$. We have proved
\[
 \E W^2\le100\eps^2+C/N
\]
for $\eps\le1/8$. Since $\log(e/(1-2\eps))\ge1$, this and \eqref{eq:median-crude} establish \eqref{eq:median-moment} for the full range.
\end{proof}
The proof keeps the exact integer replacement budget throughout and covers even sample sizes under the specified median convention. It also explains why a fixed-confidence deviation bound alone is insufficient for an expected-risk theorem: the far tail must be integrable uniformly over all admissible attacks.

\section{Reproducing the numerical illustrations}\label{app:implementation}
The five disk examples in Section~\ref{sec:disk-benchmark} are deterministic. For each row compute $m=100-2k$, $A=8/m$, and $D=\lambda_{\max}(V)(k/100)^2[1+\log(100/m)]$. Round $\min(R^2,A+D)$ only after summing.

\subsection*{Code for the disk simulation}
This is the complete calculation for Table~\ref{tab:diskmc}, using Python~3.12.14, NumPy~2.3.5, and SciPy~1.18.1. The first printed vector gives the two mean losses, and the second gives their Monte Carlo standard errors.
{\footnotesize
\begin{verbatim}
import numpy as np
from scipy.optimize import linprog

rng = np.random.default_rng(20261127)
n, runs, radius = 101, 1000, 2.
scale = np.sqrt([4., 3.])
theta = np.array([.8, -.4])
u = np.ones(2) / np.sqrt(2.)
a = 2 * np.pi * np.arange(16) / 16
U = np.column_stack((np.cos(a), np.sin(a)))
A = np.c_[np.vstack([U, -U]), -np.ones(32)]
loss = {k: [] for k in (0, 20, 45)}
for _ in range(runs):
    Z = rng.standard_normal((n, 2)) + theta / scale
    order = np.argsort(Z @ u)
    for k in loss:
        Y = Z.copy()
        Y[order[:k]] = theta / scale + 20 * u
        med = np.median(Y @ U.T, axis=0)
        fit = linprog([0, 0, 1], A_ub=A, b_ub=np.r_[med, -med],
                      bounds=[(None, None)] * 2 + [(0, None)],
                      method="highs-ds")
        assert fit.success
        T = scale * np.vstack([fit.x[:2], Y.mean(axis=0)])
        T *= np.minimum(1., radius / np.maximum(
            np.linalg.norm(T, axis=1), 1.e-15))[:, None]
        loss[k].append(np.sum((T - theta)**2, axis=1))
for k, v in loss.items():
    print(k, np.mean(v, axis=0), np.std(v, axis=0, ddof=1)/np.sqrt(runs))
\end{verbatim}
}

The accompanying reproducibility package contains the script, archived Monte Carlo tables, and validation output for the scalar experiments. From the directory containing \texttt{reproduce.py}, run
\begin{verbatim}
python reproduce.py --output results
\end{verbatim}
The script generates \texttt{median\_risk.csv}, \texttt{anisotropy.csv}, and \texttt{validation.json}. It records the random seed, simulation sizes, standard errors, and library versions. The numerical checks test the identities in Section~\ref{sec:reduction}, the binomial probabilities in Section~\ref{sec:lower}, and the normal-quantile bound in Appendix~\ref{app:quantile}.

\paragraph{Reproducibility package.} The notebook \texttt{Audit\_Hammami\_v2\_4.ipynb} runs the experiments using a Python kernel in Jupyter and compares their results with archived tables. The \texttt{README.md} file documents the environment, seeds, replicate-level files, and the use of offline data.

\subsection*{Handwritten digit classification}
In the \texttt{ml/} directory of the source archive, run the following commands after installing the dependencies in \texttt{requirements.txt}. The first script computes classification accuracy. The second measures prediction changes by margin quartile. Both use the official Optdigits splits \cite{Digits1998}.
\begin{verbatim}
python classify_digits.py --archive optdigits.zip --output . --repeats 24
python marges.py --archive optdigits.zip --output .
\end{verbatim}

The commands for reproducing the rotation experiment are in \texttt{README.md} at the root of the archive. The angle-level and replicate-level results allow the ranges reported in Section~\ref{sec:rotation} to be checked.

\section{Exploratory application to handwritten digits}\label{sec:classification}
We estimate a centre for each digit and classify each test image by its nearest centre. A training label error can shift these centres. We compare the mean, the coordinatewise median, directional medians and the geometric median. The images are real data with unknown covariance and need not satisfy the assumptions of Theorem~\ref{thm:ball}. Hall, Titterington and Xue~\cite{Hall2009} studied classifiers based on coordinatewise medians.

\subsection{Data, representation and label errors}
We use the official split of the \emph{Optical Recognition of Handwritten Digits} dataset~\cite{Digits1998}. Each image is an $8\times8$ grid of values from 0 to 16. Thirty writers contributed to the training set and thirteen other writers to the test set. From the 3,823 training images, we sample 376 images per class without replacement. We retain all 1,797 test images. Principal component analysis (PCA), fitted to the 3,760 training images without their labels, gives eight coordinates explaining $67.6\%$ of the variance.

For the directional estimator, we pair consecutive principal components in decreasing order of eigenvalue. Within each pair we divide the two coordinates by their respective standard deviations over the training set. For each class we take medians of projections onto 16 equally spaced directions on the circle and find the point that minimizes the largest absolute discrepancy from those projected medians. With an even sample size, we average the two middle observations to obtain the median. We restore the original principal component units before applying the same eight-dimensional Euclidean distance for all four classifiers. This adaptation uses fixed pairs, estimated variances and unrestricted centres. The digit experiment therefore lies outside the known-covariance Gaussian model.

At each nominal fraction $\varepsilon\in\{0\%,5\%,10\%,20\%,30\%,40\%\}$, we exchange $k=\lfloor376\varepsilon\rfloor$ images per class. In the cyclic scenario, class $c$ receives images of class $(c+1)\bmod 10$. In the mixed scenario, we draw a shift uniformly from 1 to 9 for each position in the exchange order and apply it to all ten classes. Both procedures preserve the pool of images and hence the PCA representation. In each of 24 replicates (seed 20261127), all four classifiers use the same contaminated labels and the same clean test set.

\subsection{Accuracy on held-out writers}
\begin{figure}[htbp]
\centering
\includegraphics[width=\linewidth]{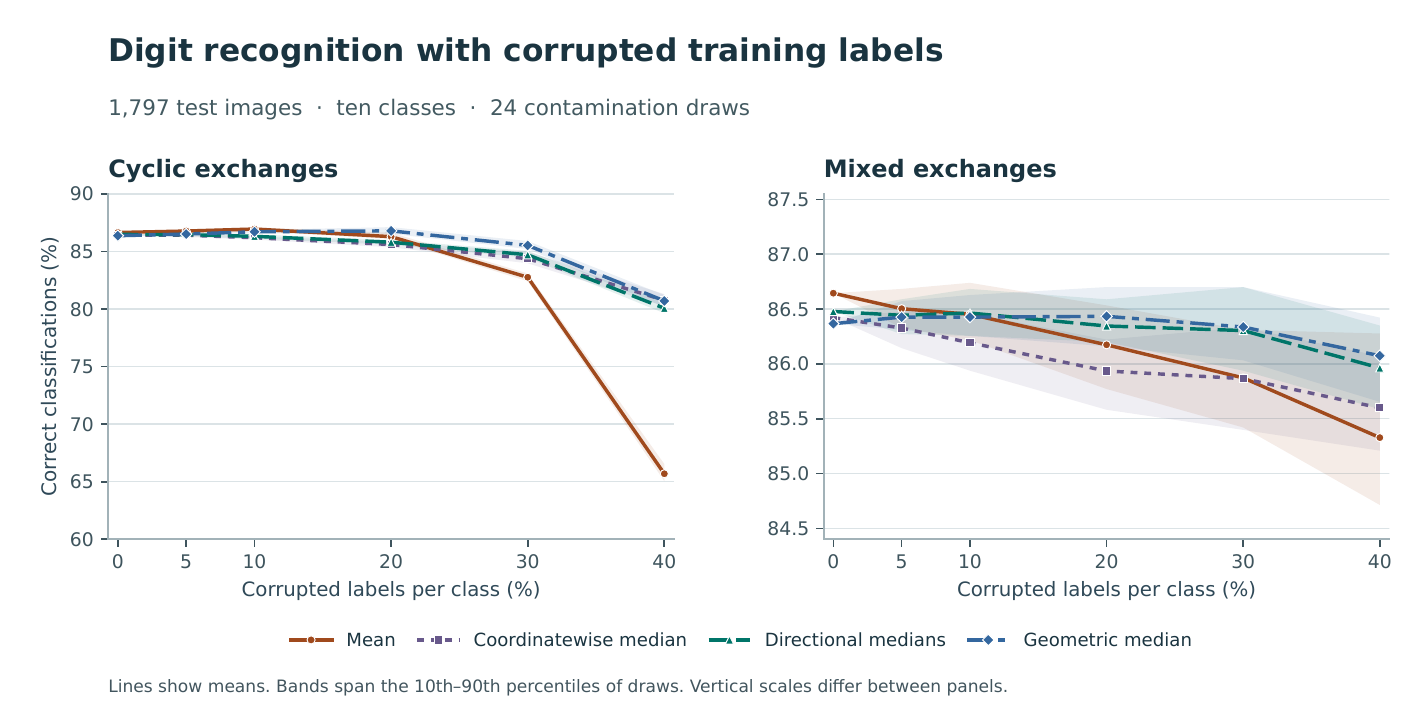}
\caption{Accuracy of the four classifiers on the official test split~\cite{Digits1998}. Bands summarize variation across label exchanges on a fixed set of test images.}\label{fig:digits-accuracy}
\end{figure}

The geometric median minimizes the sum of Euclidean distances to a class's 376 training observations in the same eight PCA coordinates used for classification. We compute it with the modified Weiszfeld algorithm of Vardi and Zhang~\cite{VardiZhang2000}. Figure~\ref{fig:digits-accuracy} compares classification accuracy for the four methods at six replacement budgets. At $k=150$, or $39.89\%$ of the 376 images per class, the classification accuracies, averaged over the same 24 draws and expressed as percentages, are as follows:
\begin{center}\small
\begin{tabular}{@{}lrr@{}}\toprule
Centre estimator & Cyclic exchanges & Mixed exchanges\\\midrule
Mean & 65.70 & 85.33\\
Coordinatewise median & 80.76 & 85.60\\
Directional medians & 80.07 & 85.96\\
Geometric median & 80.70 & 86.07\\\bottomrule
\end{tabular}
\end{center}
Under cyclic exchanges, the mean accuracy difference between the directional and geometric medians is $-0.635$ percentage points (directional minus geometric), with a 95\% $t$ interval of $[-0.795,-0.476]$. Under mixed exchanges the gap is $-0.111$ points, with interval $[-0.226,0.003]$. These pointwise intervals use 24 paired differences (23 degrees of freedom), without multiplicity adjustment. They describe variation across exchanges conditional on the fixed training and test sets. The shaded bands in the figure span the 10th to 90th percentiles across draws.

\subsection{From centre displacement to label stability}
Let $d_{(1)}(x)\le d_{(2)}(x)$ be the two smallest distances from $x$ to the reference centres. The margin $M(x)=d_{(2)}(x)-d_{(1)}(x)$ measures the advantage of the closest centre. If all centres move by at most $t$, the triangle inequality bounds the change in every distance by $t$. Whenever $M(x)>2t$, the closest centre remains closest. For instance, if the first two distances are 3 and 8 and each centre moves by at most 2, the first is at distance at most 5 and every competitor at distance at least 6.

When the reference centres are the true means $\mu_c$, let $g_0$ be their nearest-centre rule and $\widehat g$ the rule based on estimates $\widehat\mu_c$. Set $E_c=\E\norm{\widehat\mu_c-\mu_c}_2^2$. A prediction change requires either $M(X)\le 2t$ or $\max_c\norm{\widehat\mu_c-\mu_c}_2>t$. A union bound and Markov's inequality then give, for every $t>0$,
\begin{equation}\label{eq:digits-margin}
\PP\{\widehat g(X)\ne g_0(X)\}\le\PP\{M(X)\le 2t\}+t^{-2}\sum_c E_c .
\end{equation}
Under the Gaussian assumptions of Theorem~\ref{thm:ball}, each $E_c$ for the estimator constructed there is bounded in terms of the ball, covariance and replacement budget for that class. The left-hand side of~\eqref{eq:digits-margin} measures disagreement with the true-centre rule.

\begin{figure}[H]
\centering
\includegraphics[width=\linewidth]{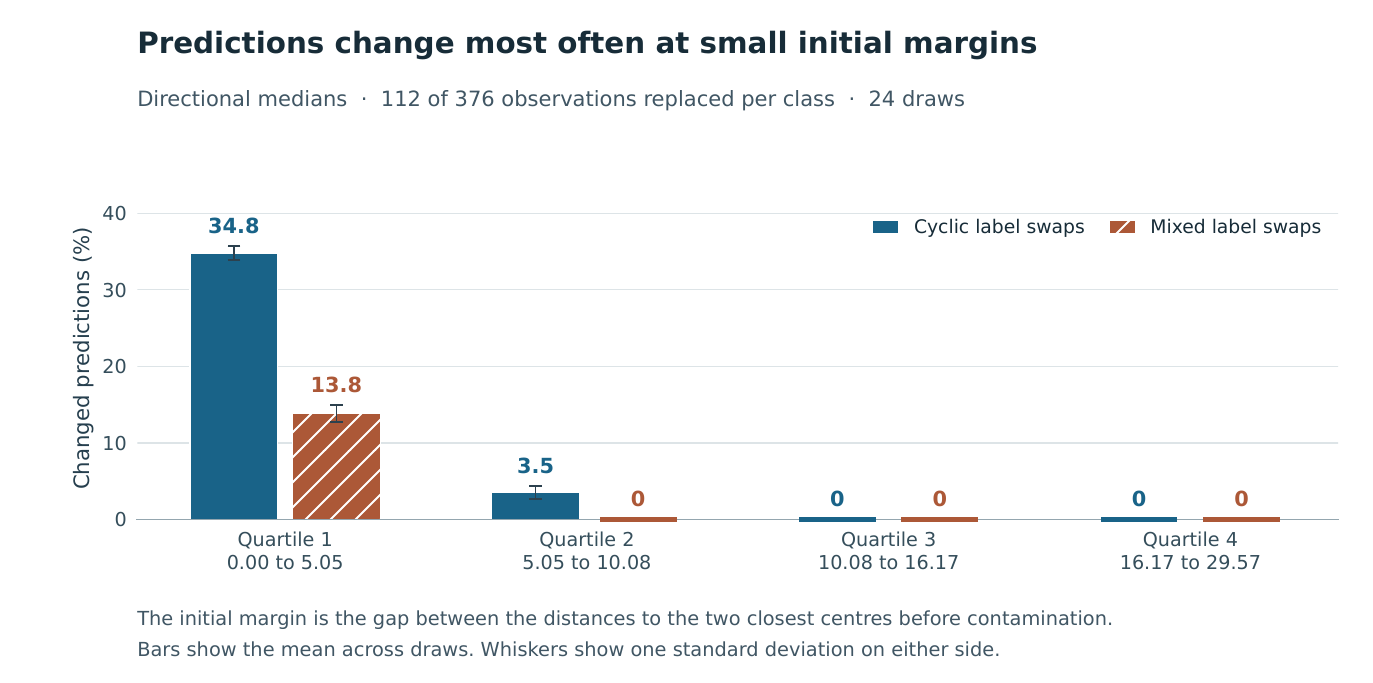}
\caption{Stability of the directional classifier relative to its predictions obtained with uncorrupted training labels. The lowest quartile contains 450 images and each remaining quartile contains 449.}\label{fig:digits-margin}
\end{figure}

For the digits, we use the directional centres fitted on the intact training set as references and split the test images into quartiles of their initial margins (Figure~\ref{fig:digits-margin}). With 112 cyclic exchanges per class, $34.8\%$ of predictions change in the lowest quartile and $3.5\%$ in the next. With mixed exchanges, the rates are $13.8\%$ and $0\%$. Neither mechanism changes a prediction in the upper half of the margin distribution in these replicates. The reference prediction may itself be incorrect.

\subsection{Sensitivity to the orientation of the estimation axes}\label{sec:rotation}
We examine how the choice of axes affects the mean, the coordinatewise median and the directional medians. At $0^\circ$ with 150 cyclic exchanges per class, the coordinatewise median is slightly more accurate than the directional medians. We retain the PCA, images, four component pairs, test split and 24 contamination draws from the preceding experiment. In each standardized pair we rotate the coordinate frame through the same angle $\alpha$, from $0^\circ$ to $90^\circ$ in increments of $5^\circ$. We estimate the centre in that frame, undo the rotation and restore the PCA units before classifying the images. This changes the orientation of the coordinatewise median and of the net of 16 directions while preserving the metric used to compare prototypes with images.

\begin{figure}[htbp]
\centering
\includegraphics[width=\linewidth]{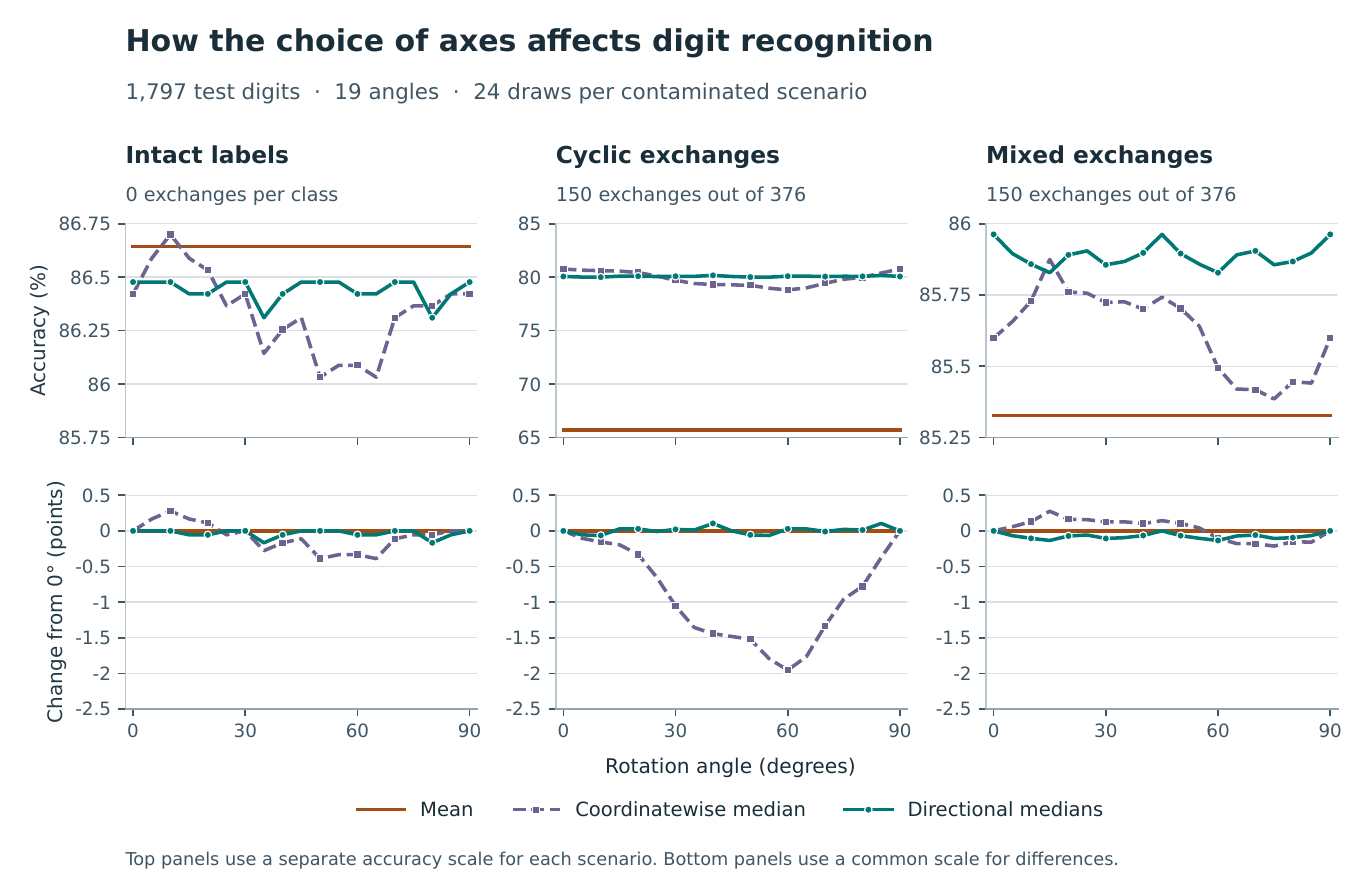}
\caption{Accuracy on the same 1,797 test images as the coordinate axes within each pair are rotated. The two contaminated scenarios use 150 exchanges out of 376 images per class. The intact control uses a single training set.}\label{fig:rotation}
\end{figure}

We measure sensitivity by the range of the mean accuracies across the 19 angles (Figure~\ref{fig:rotation}). Under cyclic exchanges, coordinatewise median accuracy varies from $78.81\%$ to $80.76\%$, a range of $1.95$ percentage points. Directional median accuracy varies from $80.00\%$ to $80.17\%$, a range of $0.17$ points. Under mixed exchanges the corresponding ranges are $0.49$ and $0.13$ points. With intact labels they are $0.67$ and $0.17$ points. The mean is unchanged at all angles, as its linearity implies.

\begin{samepage}
\looseness=-1
The same ordering holds within individual draws. In each of the 24 draws under each contamination mechanism, the directional estimator has a smaller accuracy range than the coordinatewise median. At $0^\circ$, the correct classification counts agree exactly with those in the preceding experiment. This empirical stability concerns the tested rotations within the fixed pairs. A rotation mixing components from different pairs would also change the grouping used by the estimator.
\par
\end{samepage}

\paragraph{Extension to a learned representation.}
The prototypical networks of Snell, Swersky and Zemel~\cite{Snell2017} learn a representation in which classification uses distances to prototypes. A natural extension would train an image encoder on separate data and then freeze it. Comparing the four centre estimators in that common representation would measure how the learned geometry affects accuracy and stability across margin levels.

\FloatBarrier

\end{document}